\documentclass{amsart}
\usepackage{graphicx} 

\usepackage{a4wide}
\usepackage[dvipsnames]{xcolor}
\usepackage[english]{babel} 
\usepackage[utf8]{inputenc} 
\usepackage[T1]{fontenc} 
\usepackage{amsmath}
\usepackage{amsfonts}
\usepackage{amssymb}
\usepackage{amsthm}
\usepackage{hyperref}
\usepackage{comment}
\usepackage{lmodern}
\usepackage{mathrsfs}
\usepackage{graphics}
\usepackage{enumerate}
\usepackage{pgf,tikz}
\usepackage{cases}
\usepackage{subfigure}
\usepackage{xfrac}

\usepackage{mathtools}

\def\R{\mathbb{R}}

\def\C{\mathbb{C}}
\def\N{\mathbb{N}}

\def\eps{\varepsilon}

\theoremstyle{plain}
\newtheorem{theorem}{Theorem}[section]
\newtheorem{proposition}[theorem]{Proposition}
\newtheorem{lemma}[theorem]{Lemma}
\newtheorem{corollary}[theorem]{Corollary}
\theoremstyle{remark}
\newtheorem{remark}[theorem]{Remark}
\theoremstyle{definition}
\newtheorem{definition}[theorem]{Definition}

\title[Nodal junctions and spectral properties for mixed problems]{Nodal junctions and spectral properties for mixed Dirichlet--Neumann problems in the half-disk} 
\title[Local obstructions and spectral properties for mixed problems]{Local obstructions and global spectral properties for mixed Dirichlet--Neumann problems in the half-disk} 
\author{Laura Abatangelo and Gianmaria Verzini}

\address{Laura Abatangelo
  \newline \indent Dipartimento di Matematica
  \newline \indent Politecnico di Milano
  \newline\indent Piazza Leonardo da Vinci 32, 20133 Milano, Italy}
\email{laura.abatangelo@polimi.it}

\address{Gianmaria Verzini
  \newline \indent Dipartimento di Matematica
  \newline \indent Politecnico di Milano
  \newline\indent Piazza Leonardo da Vinci 32, 20133 Milano, Italy}
\email{gianmaria.verzini@polimi.it}

\begin{document}


\begin{abstract}
We investigate the eigenbranches of the Laplacian in the upper half-disk with complementary mixed Dirichlet–Neumann 
boundary conditions, as the junction point between them moves along the diameter. 
We characterize the intersections of the two mixed spectra in terms of the vanishing order of the associated 
eigenfunctions. In particular, we prove that a second eigenfunction has a nodal arc ending at the junction point if and 
only if this point is located at the origin. Moreover, this is precisely the unique critical point of the corresponding 
second eigenvalue branch. Furthermore, we show that the angular derivative about the center of the disk, 
which is the main tool of our analysis, can be inverted up to a scalar obstruction located at the center, and we deduce a 
complete description of the structure of the eigenspaces of the two problems. Finally, we translate these results also to 
the context of Aharonov--Bohm eigenvalues for half-integer circulation.
\end{abstract}

\maketitle

\section{Introduction}

In this paper we consider the eigenvalue equation for the Laplace operator in the upper unit half-disk
$D^+:= \{ (x,y)\in \R^2: x^2+y^2<1,\ y>0 \}$, with mixed Dirichlet--Neumann conditions on the
boundary. Generally speaking, problems with mixed Dirichlet and Neumann conditions on the boundary are also called \emph{Zaremba problems} (see \cite[Section 3.1.3]{LevitinMangoubiPolterovichBOOK2023}). In particular, in the present paper we consider two special problems in the half-disk, prescribing homogeneous Dirichlet conditions on the semicircular
boundary and mixed Dirichlet--Neumann conditions on the diameter. We introduce them in the following 
\begin{definition}\label{d:auxiliary}
 The two problems
\begin{align}\label{eq:dnnd}
  \begin{cases}
   -\Delta u = \lambda u &\text{in }D^+\\
   u=0 &\text{on }\partial D^+ \setminus (t,1)\times\{0\}\\
   \frac{\partial u}{\partial \nu} =0 &\text{on }(t,1)\times\{0\}
  \end{cases}
  \quad 
  \begin{cases}
   -\Delta u = \mu u &\text{in }D^+\\
   u=0 &\text{on }\partial D^+ \setminus (-1,t)\times\{0\} \\
   \frac{\partial u}{\partial \nu} =0 &\text{on }(-1,t)\times\{0\} 
  \end{cases}
 \end{align}
 are called {\em Dirichlet--Neumann} and {\em Neumann--Dirichlet}
 eigenvalue problems for the Laplacian in the upper half-disk, respectively. 

 The point $P_t=(t,0)$ will be called the \emph{junction point} between the mixed boundary conditions on the diameter.
\end{definition}

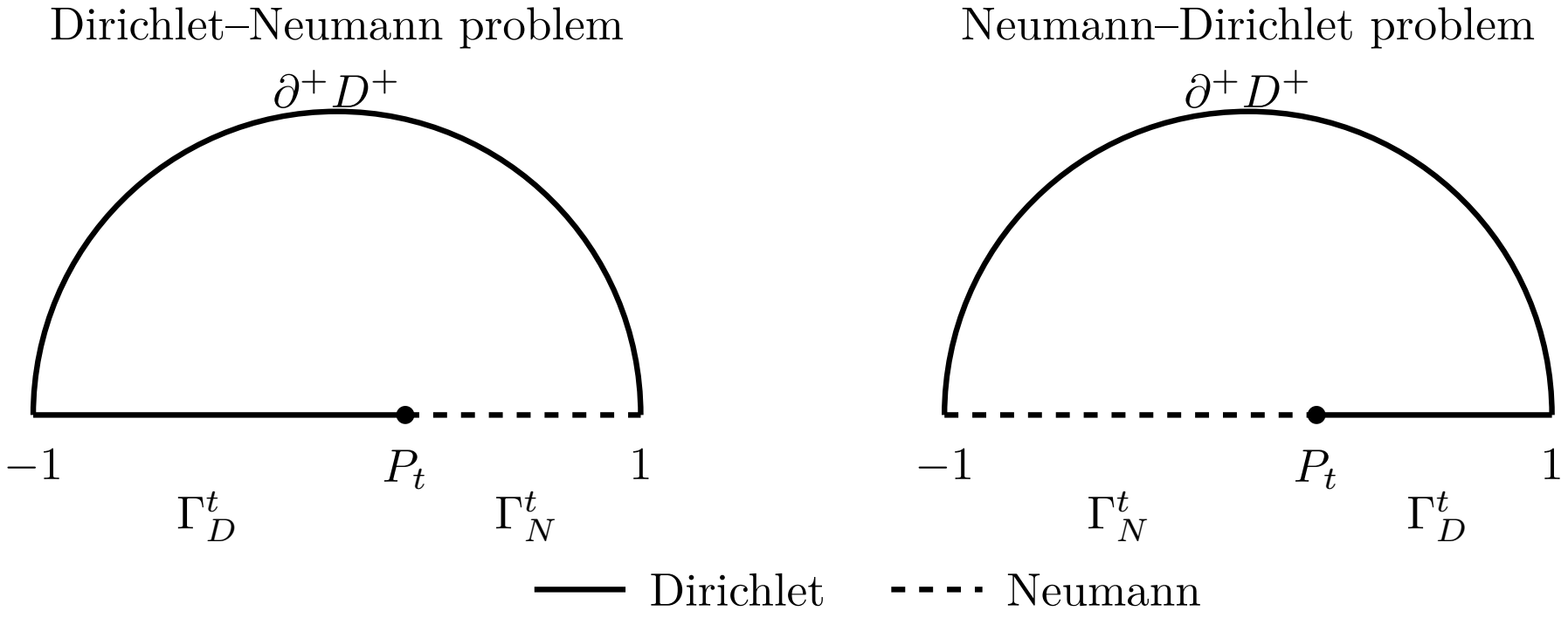
\begin{figure}[ht]
\centering
\begin{tikzpicture}[scale=1.15]

\def\R{2}
\def\tpos{0.45}

\begin{scope}[xshift=-3cm]

    \node at (0,2.55) {{Dirichlet--Neumann problem}};

    \draw[very thick]
        (\R,0) arc[start angle=0,end angle=180,radius=\R];

    \draw[very thick]
        (-\R,0) -- (\tpos,0);

    \draw[very thick,dashed]
        (\tpos,0) -- (\R,0);

    \fill (\tpos,0) circle (1.7pt);
    \node[below=4pt] at (\tpos,0) {$P_t$};

    \node[below=4pt] at (-\R,0) {$-1$};
    \node[below=4pt] at (\R,0) {$1$};

    \node at (0,2.15) {$\partial^+ D^+ $};
    \node[below=13pt] at (-0.85,0) {$\Gamma_D^t$};
    \node[below=13pt] at (1.25,0) {$\Gamma_N^t$};

\end{scope}

\begin{scope}[xshift=3cm]

    \node at (0,2.55) {{Neumann--Dirichlet problem}};

    \draw[very thick]
        (\R,0) arc[start angle=0,end angle=180,radius=\R];

    \draw[very thick,dashed]
        (-\R,0) -- (\tpos,0);

    \draw[very thick]
        (\tpos,0) -- (\R,0);

    \fill (\tpos,0) circle (1.7pt);
    \node[below=4pt] at (\tpos,0) {$P_t$};

    \node[below=4pt] at (-\R,0) {$-1$};
    \node[below=4pt] at (\R,0) {$1$};

    \node at (0,2.15) {$\partial^+ D^+ $};
    \node[below=13pt] at (-0.85,0) {$\Gamma_N^t$};
    \node[below=13pt] at (1.25,0) {$\Gamma_D^t$};

\end{scope}

\draw[very thick] (-1.7,-1.15) -- (-1.1,-1.15);
\node[right] at (-1.05,-1.15) {Dirichlet};

\draw[very thick,dashed] (0.65,-1.15) -- (1.25,-1.15);
\node[right] at (1.30,-1.15) {Neumann};

\end{tikzpicture}
\caption{The Dirichlet--Neumann and Neumann--Dirichlet problems in the upper half-disk.}
\label{fig:DN-ND}
\end{figure}

As the junction point $P_t=(t,0)$ moves along the diameter for $t\in[-1,1]$, the problems introduced in Definition \ref{d:auxiliary} give rise to two families of eigenvalues, which we denote 
$\lambda_k^{DN}(t)$ and $\lambda_k^{ND}(t)$ for any $k\in\N\setminus\{0\}$: the $k$-th eigenvalue of the Dirichlet--Neumann problem in \eqref{eq:dnnd} and of the Neumann--Dirichlet problem, respectively.

We denote $\sigma_{DN}(t)$ and $\sigma_{ND}(t)$ the spectra of the corresponding operators of the 
problems in \eqref{eq:dnnd}, consisting of the set of all spectral values (eigenvalues without multiplicity). The corresponding eigenspaces will be denoted as
\[
E_\lambda(t):=\ker(-\Delta_t^{ND}-\lambda)\,, \qquad F_\lambda(t):=\ker(-\Delta_t^{DN}-\lambda),
\]
where $-\Delta_t^{ND}$ and $-\Delta_t^{DN}$ are the operators associated to the problems in \eqref{eq:dnnd}, respectively.

Generally speaking, the spectrum of an elliptic boundary value problem depends not only
on the geometry of the domain, but also on the distribution of the
boundary conditions. For mixed Dirichlet--Neumann problems, this
dependence occurs together with the appearance of solutions singularities at the
points where the boundary condition changes. The local behavior of
solutions at such junctions has been studied in detail in
\cite{FallFelliFerreroNiang2019}. Related questions concerning spectral
stability under changes of the boundary partition have been addressed
in \cite{AbatangeloFelliLena2020}, where sharp eigenvalue asymptotics
are obtained as a Neumann portion of the boundary shrinks to a point (see also \cite{AFHL2019} for some results on the complementary situation).
The comparison of spectra under interchange of Dirichlet and Neumann
conditions provides another perspective on these questions.
Jakobson, Levitin, Nadirashvili and Polterovich
\cite{JakobsonLevitinNadirashviliPolterovich2006} constructed
nontrivial isospectral boundary decompositions, including an example
on a half-disk. Further constructions of isospectral problems with mixed boundary conditions
were presented by Levitin, Parnovski and Polterovich
\cite{LevitinParnovskiPolterovich2006}. These works motivate the
comparison of mixed spectra on a fixed domain, although the boundary
configurations considered there differ from those studied here.

Our main purpose is indeed to relate the local nodal structure of eigenfunctions at $P_t$
to the variation of their related eigenvalues. 
The present paper originates from the work \cite{Abatangelo2019} and aims to pursue the analysis
initiated there.
Starting from the same pair of complementary mixed
Dirichlet--Neumann problems on the upper half-disk, we
investigate the spectral and nodal properties of their
eigenfunctions, focusing on the relation between critical points of eigenvalue
branches, intersections of the corresponding spectra and eigenfunctions' asymptotic behavior at junction points between Dirichlet and Neumann boundary conditions on the diameter.

We now recall the standard local behavior of
nontrivial eigenfunctions of \eqref{eq:dnnd} at the Dirichlet--Neumann junction $P_t=(t,0)$, $t\in(-1,1)$: there exist
$m\in\mathbb N\cup\{0\}$ and $\Psi\neq0$ such that 
\begin{equation}\label{eq:asym}
\eps^{-\frac{2m+1}{2}} \,u(P_t+\eps (x,y)) \to \Psi(x,y) \quad \text{as }\eps\to0 \text{ in }C^2_{\text{loc}}(\overline{\R^2_+}\setminus\{0\})
\end{equation}
where $\Psi(r\cos \varphi,r\sin\varphi)=c_1 r^{(2m+1)/2}\sin\left(\frac{2m+1}{2}\varphi\right)$ for the Neumann--Dirichlet problem, whereas \mbox{$\Psi(r\cos \varphi,r\sin\varphi)=c_2 r^{(2m+1)/2}\cos\left(\frac{2m+1}{2}\varphi\right)$} for the Dirichlet--Neumann problem, for some nontrivial real constants $c_1,c_2$.
By the asymptotic expansion at Dirichlet–Neumann junctions proved in \cite{FallFelliFerreroNiang2019}, the rescaled eigenfunctions converge locally uniformly to the corresponding homogeneous profile, away from the junction point. Since away from it the boundary condition is locally purely Dirichlet or purely Neumann, standard elliptic estimates (after odd/even reflection across the flat boundary) upgrade this convergence to \(C^2_{\text{loc}}(\overline{\mathbb R^2_+}\setminus\{0\})\).
\begin{definition}
    In \eqref{eq:asym} we call \emph{vanishing order} of $u$ at $P_t$ the number $\frac{2m+1}{2}$ and write 
    \[
\operatorname{ord}_{P_t}(u)=\frac{2m+1}{2}
    \]
\end{definition}

The local behavior of eigenfunctions then
determines the local structure of the nodal set around the junction point $P_t$, since $\sin\left(\frac{2m+1}{2}\varphi\right)$ and  $\cos\left(\frac{2m+1}{2}\varphi\right)$ have exactly $m$ different zeros in $(0,\pi)$ having multiplicity 1. We introduce the following 
\begin{definition}\label{d:nodal-junction}
Let $u_t$ be an eigenfunction of one of the mixed problems in~\eqref{eq:dnnd},
and let $P_t=(t,0)$ be the junction point between the Dirichlet and
Neumann boundary conditions on the diameter. We say that $P_t$ is a \emph{nodal} junction
point for $u$ if there exists a nodal arc of $u_t$ contained in $D^+$ whose
closure contains $P_t$.
\end{definition}
By the Implicit Function Theorem we infer the following.

\begin{lemma}\label{l:nodal-junction-order}
Let $u_t$ be a nontrivial eigenfunction of either the Neumann--Dirichlet problem 
or the Dirichlet--Neumann one, with junction point $P_t=(t,0)$.
Then $P_t$ is a nodal junction point for $u$ if and only if
\[
\operatorname{ord}_{P_t}(u)\geq \frac32.
\]
\end{lemma}

In the following we state our main results.
\begin{theorem}\label{t:higher}
Let $t\in(-1,1)\setminus\{0\}$ and let
$\lambda\in\sigma_{ND}(t)\cup\sigma_{DN}(t)$. Then the following are equivalent:
\begin{enumerate}[(i)]
\item $\lambda\in\sigma_{ND}(t)\cap\sigma_{DN}(t)$;
\item there exists $u\in\bigl(E_\lambda(t)\cup F_\lambda(t)\bigr)\setminus\{0\}$
such that $\operatorname{ord}_{P_t}(u)\geq\frac32$, i.e.\ $P_t$ is a nodal junction
point for at least one eigenfunction associated with $\lambda$ of one of the two
problems in \eqref{eq:dnnd}.
\end{enumerate}
Moreover, if (i) holds, then
\[
\operatorname{ord}_{P_t}(u)\geq\tfrac32 \ \text{ for every } u\in E_\lambda(t)\setminus\{0\}
\qquad\text{or}\qquad
\operatorname{ord}_{P_t}(w)\geq\tfrac32 \ \text{ for every } w\in F_\lambda(t)\setminus\{0\}.
\]
\end{theorem}

Moreover, we can complement the previous result with the following one, establishing a relation between the vanishing order of an eigenfunction and a certain lower bound for the eigenspace dimension.
\begin{theorem}\label{t:multiplicity}
Let \(t\in(-1,1)\setminus\{0\}\). If \(\lambda\) is a multiple eigenvalue of the Neumann–Dirichlet problem, then
\[
\lambda\in \sigma_{ND}(t)\cap\sigma_{DN}(t).
\]
Moreover, if $\lambda$ has an eigenfunction $u\in E_\lambda(t)$ such that $\operatorname{ord}_{P_t}(u)\geq \frac{2m+1}{2}$, then 
\[
\dim E_\lambda(t)\ge\left\lfloor\frac m2\right\rfloor+1,
\qquad
\dim F_\lambda(t)\ge\left\lceil\frac m2\right\rceil.
\]
In particular,
\(\dim E_\lambda(t)+\dim F_\lambda(t)\ge m+1.\)
\end{theorem}

We can also establish a converse implication of the previous result. In particular, it yields a lower bound for the admissible vanishing orders given the dimension of the eigenspace. 
\begin{theorem}\label{t:vanishing-orders}
Let $t\in(-1,1)\setminus\{0\}$, let $\lambda\in\sigma_{ND}(t)$,
and set $m:=\dim E_\lambda(t)$. Then there exists
$\beta\in\{\frac12,\frac32\}$ such that
\[
\bigl\{\operatorname{ord}_{P_t}u:
u\in E_\lambda(t)\setminus\{0\}\bigr\}
=
\bigl\{\beta+2j:j=0,\ldots,m-1\bigr\}.
\]
In particular, there exists $u\in E_\lambda(t)\setminus\{0\}$ with
\[
\operatorname{ord}_{P_t}(u)\ge\frac{4m-3}{2}.
\]
The analogous statement holds for the Dirichlet--Neumann problem.
\end{theorem}

\begin{remark}\label{rem:centered-junction}
When $t=0$ separation of variables gives
\[
\sigma_{ND}(0)=\sigma_{DN}(0)
=\bigl\{j_{n+1/2,k}^{\,2}:n\geq0,\ k\geq1\bigr\},
\]
where $j_{\nu,k}$ denotes the $k$-th positive zero of $J_\nu$ (see the proof of Proposition \ref{p:intersection}).
Each eigenvalue is simple for either mixed problem, and every
corresponding nontrivial eigenfunction has vanishing order $n+1/2$
at the origin. Consequently, the restriction $t\neq0$ in Theorems~\ref{t:higher}--\ref{t:vanishing-orders} is
necessary. Indeed, for $n=0$ the eigenvalue belongs to both spectra,
although neither eigenfunction has a nodal junction point.
\end{remark}

As a consequence of these three main results, we also have the following.
\begin{corollary}\label{cor:higher-nodal-junctions}
For every $j\ge3$, there exists a unique $t_j^*\in(-1,0)$ such that
\[
\lambda_j^{ND}(t_j^*)=\lambda_{j+1}^{DN}(t_j^*),
\]
and $P_{t_j^*}$ is a nodal junction point for at least one
eigenfunction of the Neumann--Dirichlet problem associated
with $\lambda_j^{ND}(t_j^*)$, or of the Dirichlet--Neumann
problem associated with $\lambda_{j+1}^{DN}(t_j^*)$.

If this common eigenvalue is simple for both problems, then 
exactly one of them is critical:
\[
\text{either}\quad(\lambda_j^{ND})'(t_j^*)=0,
\qquad\text{or}\quad
(\lambda_{j+1}^{DN})'(t_j^*)=0.
\]
\end{corollary}
\begin{remark}
When $t=0$, let $j$ be the index such that
$\lambda_j^{ND}(0)=\lambda_j^{DN}(0)=j_{n+1/2,k}^{\,2}$.
By Proposition~\ref{p:shapeder},
\[
\begin{cases}
(\lambda_j^{ND})'(0)=-(\lambda_j^{DN})'(0)<0,
    & \text{when } n=0,\\[2mm]
(\lambda_j^{ND})'(0)=(\lambda_j^{DN})'(0)=0,
    & \text{when } n\geq1.
\end{cases}
\]
Thus the two branches cross transversely when $n=0$, whereas
they intersect with a common horizontal tangent when $n\geq1$.
\end{remark}

The proofs of the above results rely on the angular derivative $\partial_\theta$ about the center of the disk
which, whenever $t\neq0$, maps any eigenfunction of one of the problems in \eqref{eq:dnnd} having vanishing order
at least $\frac32$ at $P_t$ into an eigenfunction of the complementary problem, associated with the same
eigenvalue and having vanishing order decreased by one (see Lemma \ref{l:trick} below). It is then natural to
wonder whether such operation can be inverted, that is, which eigenfunctions admit an angular primitive solving
the complementary problem. It turns out that the only obstruction is a scalar quantity, which is located at the
center $O:=(0,0)$ of the disk, rather than at the junction point.

More precisely, let $t\in(-1,1)\setminus\{0\}$ and let $u$ be an eigenfunction of one of the problems in
\eqref{eq:dnnd}, associated with the eigenvalue $\lambda$. Since $O\neq P_t$, in a neighborhood of $O$ the
function $u$ satisfies on the diameter either the Neumann or the Dirichlet condition. Denoting with $I_t$ the open
interval having endpoints $0$ and $t$, and with $J_0$ the Bessel function of the first kind of order zero, we
define
\begin{equation}\label{eq:ellO}
\ell_O(u):=
\begin{cases}
u(O) & \text{if $u$ satisfies the Neumann condition near }O,\\[2mm]
\displaystyle\int_{I_t} J_0\bigl(\sqrt{\lambda}\,|x|\bigr)\,\partial_y u(x,0)\,dx & \text{if $u$ satisfies the Dirichlet condition near }O.
\end{cases}
\end{equation}
Notice that $u$ is smooth up to the boundary near $O$, while $\partial_y u(\cdot,0)$ is integrable near $P_t$ (see
\eqref{eq:gradu} below), so that $\ell_O(u)$ is well defined; moreover, $\ell_O$ is linear
both on $E_\lambda(t)$ and on $F_\lambda(t)$. In the Dirichlet case we have that $u(O)=0$, and the role of the value
of $u$ at the center is played by a weighted flux of $u$ across the segment joining $O$ and $P_t$.
\begin{theorem}\label{t:primitive}
Let $t\in(-1,1)\setminus\{0\}$ and let $u$ be a nontrivial eigenfunction of one of the problems in \eqref{eq:dnnd},
associated with the eigenvalue $\lambda$. The following are equivalent:
\begin{enumerate}[(i)]
\item there exists an eigenfunction $W$ of the complementary problem, associated with the same eigenvalue
$\lambda$, such that $\partial_\theta W=u$ in $D^+$;
\item $\ell_O(u)=0$.
\end{enumerate}
Moreover, in such a case $W$ is unique and
\[
\operatorname{ord}_{P_t}(W)=\operatorname{ord}_{P_t}(u)+1.
\]
\end{theorem}
Combining Theorem \ref{t:primitive} with the previous results, we obtain the following complete description of
the eigenspaces of the two problems.
\begin{theorem}\label{t:structure}
Let $t\in(-1,1)\setminus\{0\}$, $\lambda\in\sigma_{ND}(t)\cup\sigma_{DN}(t)$ and
\[
M:=\dim E_\lambda(t)+\dim F_\lambda(t).
\]
Then there exists $u\in E_\lambda(t)\cup F_\lambda(t)$, unique up to a multiplicative constant, such that, writing
$u_q:=\partial_\theta^q u$ for $q=0,\dots,M-1$, the following properties hold:
\begin{enumerate}[(i)]
\item each $u_q$ belongs to $H^1(D^+)$ and it is an eigenfunction associated with $\lambda$, of the same problem as
$u$ if $q$ is even, and of the complementary one if $q$ is odd;
\item $\operatorname{ord}_{P_t}(u_q)=M-\frac12-q$ for every $q=0,\dots,M-1$;
\item the functions $u_q$ with $q$ even form a basis of the eigenspace containing $u$, and those with $q$ odd form
a basis of the other one;
\item $\ell_O(u_0)\neq0$, while $\ell_O(u_q)=0$ for every $q=1,\dots,M-1$.
\end{enumerate}
In particular, $\left|\dim E_\lambda(t)-\dim F_\lambda(t)\right|\le1$ and
\[
\bigl\{\operatorname{ord}_{P_t}(v):\ v\in \bigl(E_\lambda(t)\cup F_\lambda(t)\bigr)\setminus\{0\}\bigr\}
=\left\{\tfrac12,\tfrac32,\dots,M-\tfrac12\right\}.
\]
\end{theorem}
\begin{remark}\label{r:ladder}
Theorem \ref{t:structure} says that, when $t\neq0$, the eigenfunctions of the two problems associated with the
same eigenvalue are organized in a single chain: the angular derivative moves downwards along the chain, as long
as the vanishing order at $P_t$ is at least $\frac32$, while the angular primitive moves upwards, as long as
$\ell_O$ vanishes. In particular, the conclusions of Theorems \ref{t:higher}, \ref{t:multiplicity} and
\ref{t:vanishing-orders} can be read off from the chain (even though such results are used in the proof of Theorem
\ref{t:structure}). Moreover, by Theorems \ref{t:primitive} and \ref{t:structure}, we have that
$\lambda\in\sigma_{ND}(t)\cap\sigma_{DN}(t)$ if and only if there exists
$u\in\bigl(E_\lambda(t)\cup F_\lambda(t)\bigr)\setminus\{0\}$ such that $\ell_O(u)=0$. This is the counterpart of
Theorem \ref{t:higher}, the junction point being replaced by the center of the disk: for instance, an eigenfunction
which satisfies the Neumann condition near $O$ and vanishes at $O$ can exist only if $\lambda$ belongs to both
spectra. On the other hand, if $\lambda$ belongs to only one of the two spectra, then $M=1$ and the corresponding
eigenfunctions satisfy $\ell_O\neq0$, see Corollary \ref{c:center} below.
\end{remark}

As the case of the first eigenfunction is addressed in the paper \cite{Abatangelo2019}, here we also 
focus on the case of the second eigenvalues. In this case we obtain the following.

\begin{theorem}\label{t:uniquetriplepoint}
    Let $u_t$ be a second eigenfunction to one of the problems in \eqref{eq:dnnd}. Then $P_t=(t,0)$ is a nodal junction point if and only if $t=0$. In this case, there is only one interior nodal line ending at $P_t$, that is $\operatorname{ord}_{P_t}(u_t)=3/2$. 
\end{theorem}

\begin{theorem}\label{t:uniquecriticalpoint}
Let \(t\mapsto \lambda_2^{ND}(t) \big( \lambda_2^{DN}(t) \big)\) be the second eigenvalue branch of the Neumann--Dirichlet problem in \eqref{eq:dnnd} (Dirichlet--Neumann problem, respectively). Then
$$
\frac{d}{dt}\lambda_2^{ND}(t)=0
\Longleftrightarrow
t=0 \qquad \text{and}\qquad \frac{d}{dt}\lambda_2^{DN}(t)=0
\Longleftrightarrow
t=0 .
$$
\end{theorem}
Moreover, for every $t\neq0$ the second eigenfunctions $u_t$ of the problems in \eqref{eq:dnnd} satisfy
$\ell_O(u_t)\neq0$; in particular, they do not vanish at the center of the disk, whenever they satisfy the Neumann
condition there (see Corollary \ref{c:center}).

In order to achieve our main aim, we first establish continuity of eigenbranches for $t\in[-1,1]$ and recall 
their strict
monotonicity (Section \ref{sec:general}). We then prove that the
second eigenvalues of the problems in \eqref{eq:dnnd} are simple and that a second eigenfunction has
an interior nodal arc ending at $P_t$ if and only if $t=0$.
At this point its vanishing order is exactly $3/2$ (Section \ref{s:trick}).
A formula expressing the derivative of a simple eigenvalue in terms
of the (squared) coefficient of the leading $r^{1/2}$ singularity
shows that $t=0$ is also the unique critical point of each second
eigenvalue branch (Section \ref{sec:second_branch}).
The angular derivative about the center of the disk provides the common
thread of our analysis. It commutes with the Laplacian and, whenever it
belongs to $H^1(D^+)$, transforms an eigenfunction of one mixed problem
into an eigenfunction of the complementary problem with the same
eigenvalue. For $t\neq 0$, this regularity holds precisely when the
vanishing order at $P_t$ is at least $3/2$. This observation connects
the local nodal structure at the junction to spectral comparisons,
leading both to the simplicity of the second eigenvalues and to the
characterization of the intersections of the two mixed spectra (Theorem \ref{t:higher} and Section 
\ref{s:higher}). Finally, in Section \ref{s:primitive} we invert the angular derivative: we construct the angular primitive 
of an eigenfunction, we show that it solves the complementary problem if and only if $\ell_O$ vanishes, and we prove
Theorems \ref{t:primitive} and \ref{t:structure}.

The present analysis is closely related to the study of Aharonov--Bohm operators with half-integer circulation. In 
particular, in \cite{Abatangelo2019} and \cite{BonnaillieHelffer2013}, the spectral problem in the disk is reduced, by 
exploiting the symmetry with respect to the axis containing the pole, to the union of the two problems in \eqref{eq:dnnd}. 
This correspondence provides a natural motivation for the two auxiliary problems considered here and for the study of their 
eigenvalue branches as the junction point moves along the diameter. More recently, in \cite{AF2025} the authors 
investigated the bifurcation of double Aharonov--Bohm eigenvalues when the pole moves away from the center, showing in 
particular that, in the disk, the double eigenvalues at the center split into distinct branches in a neighborhood of the 
origin. 
From this point of view, our results provide a complementary description of the spectral mechanism underlying such a 
bifurcation. In Section \ref{a:AB} we recall the key results on isospectrality with Aharonov--Bohm operators. Working 
directly with problems \eqref{eq:dnnd} we are able to deduce
strong conclusions when the considered domain is the disk: the triple point for the third Aharonov--Bohm eigenfunctions 
appears only when the operator pole is located at the origin (see Corollary \ref{c:uniquetriplepointAB}); eigenfunctions 
showing high vanishing orders at the pole imply a lower bound on the dimension of the associated eigenspace (see Corollary 
\ref{c:multiplicityAB}); as well as a given eigenspace dimension implies certain vanishing order for the associated 
eigenfunctions at the pole (see Corollary \ref{cor:AB-vanishing-orders}). Finally, when the pole is not 
located at the origin and the eigenvalue is simple, the associated eigenfunction can vanish at the origin only if it 
vanishes on the whole segment which joins the pole with the boundary and contains the origin 
(see Corollary \ref{c:AB-center}).

\subsection{Notations and conventions}
Throughout the paper, eigenvalues are arranged in non-decreasing order and are repeated according to their multiplicity.

Since we are dealing with weak solutions to the problems in \eqref{eq:dnnd}, we introduce the function spaces
\begin{align}
&H_t^{DN}
:=
\left\{
v\in H^1(D^+):
v=0\ \text{on }\partial D^+\setminus\bigl((t,1)\times\{0\}\bigr)
\right\} \label{eq:HDN}\\
&H_t^{ND}
:=
\left\{
v\in H^1(D^+):
v=0\ \text{on }\partial D^+\setminus\bigl((-1,t)\times\{0\}\bigr)
\right\},\label{eq:HND}
\end{align}
so that the Dirichlet--Neumann problem is meant as
$\lambda\in\mathbb R$ and $u\in H_t^{DN}\setminus\{0\}$ such that
\begin{equation}\label{eq:weak-DN}
\int_{D^+}\nabla u\cdot\nabla\varphi\,dx\,dy
=
\lambda\int_{D^+}u\varphi\,dx\,dy
\qquad\text{for every }\varphi\in H_t^{DN},
\end{equation}
and similarly for the Neumann--Dirichlet problem. The homogeneous Dirichlet conditions are imposed in the
trace sense, whereas the homogeneous
Neumann conditions are encoded in the variational identities. The standard Courant--Fischer characterization of eigenvalues establishes
\begin{equation}\label{eq:courantfisher}
 \lambda_k^{DN}(t) = \min_{\stackrel{E\subset H^{DN}_t}{\mathrm{dim}E=k}}\ 
 \max_{u\in E \setminus\{0\}} R[u], \qquad \text{where }R[u]:=\frac{\| \nabla u \|^2}{ \|u\|^2}=\frac{\int_{D^+} |\nabla u|^2}{\int_{D^+} u^2},
\end{equation}
and an analogous expression for $\lambda_k^{ND}(t)$.

For simplicity, throughout the paper we will also denote
\[
\partial^+ D^+ =\{(x,y):x^2+y^2=1,\ y>0\}
\]
and $\Gamma_D^t$, $\Gamma_N^t$ will denote the Dirichlet and Neumann part on the flat boundary (diameter) in the problems in \eqref{eq:dnnd}, respectively.

In this way, we point out the spaces
$$
H^{DN}_{1}=H^{ND}_{-1}=H^1_0(D^+)
$$
corresponding to the pure Dirichlet problem, and
$$
H^{DN}_{-1}
= H^{ND}_{1}=
\left\{
u\in H^1(D^+):u=0\ \text{on }\partial^+ D^+ 
\right\}
$$
corresponding to the problem with Dirichlet condition on $\partial^+ D^+ $ and Neumann condition on the whole diameter.

In general, we will use $(\rho,\theta)$ to denote the polar coordinates centered at the origin, whereas $(r,\varphi)$ will be the polar coordinates centered at $P_t=(t,0)$, $t\neq0$. In both cases the angular variable varies in $[0,\pi]$.

\section{General properties of eigenbranches}\label{sec:general}

In this section we consider the eigenbranches, establishing their main key property to start our analysis, that is continuity up to boundary with respect to the parameter $t$.

\subsection{Continuity in the open interval}

\begin{lemma}\label{l:continuity1}
For any $k\in\N\setminus\{0\}$ the maps 
\[
 t \mapsto \lambda^{DN}_k(t) \quad t \mapsto \lambda^{ND}_k(t)
 \qquad \text{are continuous in }(-1,1). 
\]
\end{lemma}
\begin{proof}
We prove the continuity of \(t\mapsto \lambda_k^{DN}(t)\), the argument for \(t\mapsto \lambda_k^{ND}(t)\) being completely analogous.
Fix \(a\in(-1,1)\) and  let
\begin{equation}\label{eq:campo}
X(x,y)=\eta(x)\chi(y)e_1 \in C^\infty(\overline{D^+};\mathbb R^2),
\end{equation}
where \(\eta\in C_c^\infty((-1,1))\) satisfies \(\eta\equiv1\) in a neighborhood of \(a\), while \(\chi\) is a smooth cut-off function in $(0,1)$ equal to \(1\) near \(y=0\) and supported in a sufficiently small neighborhood of the diameter.
For \(s\) in a neighborhood of the origin, we define
$$
\Phi_s(x)=x+sX(x).
$$
Then \(\Phi_s\) is a bi-Lipschitz diffeomorphism of \(D^+\) onto itself, it is equal to the identity in a neighborhood of $\partial^+ D^+ $, and
$$
\Phi_0=\operatorname{Id},
\qquad
\Phi_s(a,0)=(a+s,0).
$$
Roughly speaking, $\Phi_s$ is moving the junction point $t$ in the boundary conditions a little forward (or backward, according to the sign of $s$).
Moreover,
$$
\Phi_s\rightarrow \operatorname{Id}
\qquad\text{in }W^{1,\infty}(D^+) \text{ as }s\to0.
$$
In this way, \(u \in H_{a+s}^{DN}\) if and only if
$
v:=u\circ \Phi_s \in H_a^{DN}$ (see \eqref{eq:HDN} for the definition of the function spaces). 
Therefore, after the change of variables \(y=\Phi_s(x)\), the \(k\)-th eigenvalue \(\lambda_k^{DN}(a+s)\) admits the min--max characterization
$$
\lambda_k^{DN}(a+s)
=
\min_{\substack{E\subset H_a^{DN}\\ \dim E=k}}
\ \max_{v\in E\setminus\{0\}}
\frac{\mathfrak a_s(v,v)}{\mathfrak m_s(v,v)},
$$
where we denote
$$
\mathfrak a_s(v,v)
=
\int_{D^+} A_s\nabla v\cdot\nabla v\,dx,
\qquad
\mathfrak m_s(v,v)
=
\int_{D^+} J_s v^2\,dx,
$$
with $J_s:=|\det D\Phi_s|$ and $A_s:=J_s\,D\Phi_s^{-1}D\Phi_s^{-T}$.
By the convergence
$
\Phi_s\to \operatorname{Id}$
 in $W^{1,\infty}(D^+)$
we deduce that
$$
A_s\to I,
\qquad
J_s\to 1
\quad \text{as }s\to0 \text{ uniformly in \(D^+\).}
$$ 
Hence there exists \(\varepsilon_s\to0\) as $s\to0$ such that, for every \(v\in H_a^{DN}\),
\begin{align*}
    (1-\varepsilon_s)\int_{D^+}|\nabla v|^2
\leq
\mathfrak a_s(v,v)
\leq
(1+\varepsilon_s)\int_{D^+}|\nabla v|^2,\\
(1-\varepsilon_s)\int_{D^+}v^2
\leq
\mathfrak m_s(v,v)
\leq
(1+\varepsilon_s)\int_{D^+}v^2.
\end{align*}
Consequently,
$$
\frac{1-\varepsilon_s}{1+\varepsilon_s}
\frac{\displaystyle\int_{D^+}|\nabla v|^2}
     {\displaystyle\int_{D^+}v^2}
\leq
\frac{\mathfrak a_s(v,v)}{\mathfrak m_s(v,v)}
\leq
\frac{1+\varepsilon_s}{1-\varepsilon_s}
\frac{\displaystyle\int_{D^+}|\nabla v|^2}
     {\displaystyle\int_{D^+}v^2},
$$
and applying the min--max principle on the fixed space \(H_a^{DN}\), we obtain
$$
\frac{1-\varepsilon_s}{1+\varepsilon_s}\,
\lambda_k^{DN}(a)
\leq
\lambda_k^{DN}(a+s)
\leq
\frac{1+\varepsilon_s}{1-\varepsilon_s}\,
\lambda_k^{DN}(a).
$$
Letting \(s\to0\), it follows that
$
\lambda_k^{DN}(a+s)\longrightarrow\lambda_k^{DN}(a)$
and since \(a\in(-1,1)\) is arbitrary, the proof is concluded.
\end{proof}


\subsection{Continuity up to the boundary points}

To prove continuity up to the boundary, it is useful to notice some monotonicity property.
\begin{remark}\label{r:monotonicity}
By 
\eqref{eq:courantfisher},
if $-1\le t_1 \leq t_2\le1$ then $H^{DN}_{t_2}\subseteq H^{DN}_{t_1}$ and then 
$\lambda_j^{DN}(t_2)\geq\lambda_j^{DN}(t_1)$ for any $j\geq1$,
i.e. the function $t\mapsto \lambda_j^{DN}(t)$ is monotone non-decreasing for any $j\geq1$. 
As well, the function $t\mapsto \lambda_j^{ND}(t)$ is monotone non-increasing for any $j\geq1$.

Alternatively, one can also see it by noting that $\lambda_j^{DN}(t) = \lambda_j^{ND}(-t)$ because of the symmetry of the disk. 
\end{remark}

\begin{lemma}\label{l:continuity2}
For any $k\in\N\setminus\{0\}$ the maps 
\[
 t \mapsto \lambda^{DN}_k(t) \quad t \mapsto \lambda^{ND}_k(t)
 \qquad \text{are continuous even at }t=\pm1. 
\]
\end{lemma}
\begin{proof}
As in Lemma \ref{l:continuity1}, we argue for $\lambda_k^{DN}$, being the other case completely analogous.

Let first \(t\to1^{-}\). By the  monotonicity result established in Remark \ref{r:monotonicity}, the limit
$$
\ell:=\lim_{t\to1^-}\lambda_k^{DN}(t)
$$
exists and satisfies
\begin{equation}\label{eq:ineq1}
\ell\leq \lambda_k^{DN}(1).    
\end{equation}
To prove the opposite inequality, consider a sequence \(t_n\to1^-\), and let
\(u_{1,n},\ldots,u_{k,n}\) be \(L^2(D^+)\)-orthonormal eigenfunctions associated with the first \(k\) eigenvalues of the Dirichlet--Neumann problem with junction point \((t_n,0)\). Since
$$
\lambda_j^{DN}(t_n)\leq \lambda_k^{DN}(1),
\qquad j=1,\ldots,k,
$$
the sequences \(u_{j,n}\) are bounded in \(H^1(D^+)\). Up to subsequences,
$$
u_{j,n}\rightharpoonup u_j
\quad\text{in }H^1(D^+),
\qquad
u_{j,n}\to u_j
\quad\text{in }L^2(D^+).
$$
For every \(s<1\), if \(n\) is sufficiently large then \(t_n>s\), and hence \(u_{j,n}=0\) on
$\partial^+ D^+ \cup((-1,s)\times\{0\})$.
Passing to the limit, using the weak continuity of the trace, and then letting \(s\to1^-\), we obtain
$$
u_j\in H^1_0(D^+).
$$
Moreover, the limit functions \(u_1,\ldots,u_k\) remain \(L^2\)-orthonormal. Therefore, by the min--max principle and the weak lower semicontinuity of the Dirichlet energy,
\begin{equation}\label{eq:ineq2}
\lambda_k^{DN}(1)
\leq
\liminf_{n\to\infty}\lambda_k^{DN}(t_n).    
\end{equation}
By \eqref{eq:ineq1} and \eqref{eq:ineq2} we deduce
$$
\lim_{t\to1^-}\lambda_k^{DN}(t)
=
\lambda_k^{DN}(1).
$$
Let now \(t\to-1^+\). By the monotonicity result established in Remark \ref{r:monotonicity},
$$
\lambda_k^{DN}(t)\geq\lambda_k^{DN}(-1),
$$
so that it is enough to prove the opposite inequality for the limit as \(t\to-1^+\). To start with, we note that
$$
\overline{\bigcup_{t>-1}H_t^{DN}}^{\,H^1(D^+)}
=
H_{-1}^{DN}.
$$
Indeed, the additional Dirichlet portion
$$
(-1,t)\times\{0\}
$$
shrinks to the single point \((-1,0)\) as \(t\to-1^+\), and a point has zero \(H^1\)-capacity in dimension two. Consequently, every function in \(H_{-1}^{DN}\) can be approximated in \(H^1(D^+)\) by functions which vanish in a neighborhood of \((-1,0)\), and hence belong to \(H_t^{DN}\) for \(t>-1\) sufficiently close to \(-1\).
Let \(E\subset H_{-1}^{DN}\) be a \(k\)-dimensional subspace realizing 
the min--max characterization of \(\lambda_k^{DN}(-1)\). Using the previous density property, we can approximate a basis of \(E\) in \(H^1(D^+)\) by functions belonging to \(H_t^{DN}\). The corresponding Rayleigh quotients converge uniformly on the unit sphere of \(E\), and therefore
$$
\limsup_{t\to-1^+}\lambda_k^{DN}(t)
\leq
\lambda_k^{DN}(-1).
$$
Together with monotonicity, this yields
$$
\lim_{t\to-1^+}\lambda_k^{DN}(t)
=
\lambda_k^{DN}(-1),
$$
concluding the proof.
\end{proof}


\subsection{Strict monotonicity and consequences}

We now recall the \emph{strict} monotonicity for eigenbranches considered in Remark \ref{r:monotonicity}. It is proved in \cite[Proposition 2.3]{LotoreichikRohleder20017}.
\begin{theorem}\label{t:monotonicity}
If $-1\leq t_1 < t_2\leq 1$ then $\lambda_j^{DN}(t_2)>\lambda_j^{DN}(t_1)$ for any $j\geq1$,
i.e. the function $t\mapsto \lambda_j^{DN}(t)$ is strictly increasing for any $j\geq1$. 
As well, the function $t\mapsto \lambda_j^{ND}(t)$ is strictly decreasing for any $j\geq1$.
\end{theorem}

As a byproduct of the strict monotonicity and continuity up to the boundary, we obtain the following result, which is peculiar to the second eigenbranch.
\begin{proposition}\label{p:intersection}
If $t\in(-1,1)$ then 
    $$
\lambda^{ND}_2(t)\in \sigma_{DN}(t)
\Longleftrightarrow t=0,
$$
as well as 
\[
\lambda^{DN}_2(t)\in \sigma_{ND}(t)
\Longleftrightarrow t=0.
\]
Moreover, in both cases at $t=0$ the associated eigenfunctions have vanishing orders equal to $\frac32$, both exhibiting a nodal junction point.
\end{proposition}
\begin{proof}
Let first $t=0$. By standard separation of variables, the (complete) system of separated eigenfunctions for the Neumann--Dirichlet problem is made of
\[
u_{n,m}^{ND}(\rho,\theta)
=
J_{n+1/2}\bigl(j_{n+1/2,m}\rho\bigr)
\sin\left(\left(n+\frac12\right)\theta\right),
\]
with eigenvalues
\begin{equation}\label{eq:bessel}
\lambda_{n,m}=j_{n+1/2,m}^2,
\qquad n\geq0,\quad m\geq1.    
\end{equation}
In the same way, the (complete) system of separated eigenfunctions for the Dirichlet--Neumann problem is made of
\[
u_{n,m}^{DN}(\rho,\theta)
=
J_{n+1/2}\bigl(j_{n+1/2,m}\rho\bigr)
\cos\left(\left(n+\frac12\right)\theta\right)
\]
and the corresponding eigenvalues are again the same as in \eqref{eq:bessel}.
This implies
\[
\lambda_j^{ND}(0)=\lambda_j^{DN}(0)
\qquad\text{for every }j\geq1.
\]
We now identify the first two levels. Since by \cite[\S~3.4, p.~54, formula~(3)]{Watson}
\[
J_{1/2}(s)
=
\sqrt{\frac{2}{\pi s}}\sin s, 
\qquad 
J_{3/2}(s)
=
\sqrt{\frac{2}{\pi s}}
\left(\frac{\sin s}{s}-\cos s\right),
\]
we have
\[
j_{1/2,1}=\pi,
\qquad
j_{1/2,2}=2\pi,
\]
and $j_{3/2,1}$ is the first positive solution of
\(\tan s=s\).
Hence
\[
\pi<j_{3/2,1}<\frac{3\pi}{2}<2\pi=j_{1/2,2}.
\]
Since $j_{\nu,1}$ is strictly increasing with respect to $\nu$, it follows
that
\begin{equation}\label{eq:eigenv2}
\lambda_1^{ND}(0)=\lambda_1^{DN}(0)=j_{1/2,1}^2
\qquad
\lambda_2^{ND}(0)=\lambda_2^{DN}(0)=j_{3/2,1}^2.
\end{equation}
The corresponding second eigenfunctions are therefore, up to a
multiplicative constant,
\[
u_2^{ND}(\rho,\theta)
=
J_{3/2}\bigl(j_{3/2,1}\rho\bigr)
\sin\frac{3\theta}{2},
\qquad
u_2^{DN}(\rho,\theta)
=
J_{3/2}\bigl(j_{3/2,1}\rho\bigr)
\cos\frac{3\theta}{2}.
\]
Finally, using the expansion (see \cite[\S~3.1, p.~40, formula~(8)]{Watson})
\[
J_\nu(s)
=
\frac{1}{\Gamma(\nu+1)}
\left(\frac{s}{2}\right)^\nu
+O(s^{\nu+2})
\qquad\text{as }s\to0,
\]
we obtain
\[
u_2^{ND}(\rho,\theta)
=
c_{ND}\,\rho^{3/2}\sin\frac{3\theta}{2}
+o(\rho^{3/2}), \qquad 
u_2^{DN}(\rho,\theta)
=
c_{DN}\,\rho^{3/2}\cos\frac{3\theta}{2}
+o(\rho^{3/2}),
\]
with $c_{ND},c_{DN}\neq0$. Therefore both second eigenfunctions have
vanishing order exactly $3/2$ at the origin.
    Moreover, $\lambda_1^{ND}(0)=\lambda_1^{DN}(0) < \lambda_2^{ND}(0)=\lambda_2^{DN}(0)$ and at the endpoints it is clear that 
    \[
    \lambda_1^{DN}(1) = \lambda_2^{ND}(1)=j_{1,1}^2 \qquad \text{and} \qquad \lambda^{ND}_2(-1)=\lambda^{DN}_3(-1)=j_{2,1}^2.
    \]
    By the strict monotonicity of the eigenbranches with respect to $t$ stated in Theorem \ref{t:monotonicity} we have
    \begin{align*}
    \lambda^{DN}_1(t)
<
\lambda^{ND}_2(t)
<
\lambda^{DN}_2(t) \quad \text{for }t\in(0,1)\\  \lambda^{DN}_2(t)
<
\lambda^{ND}_2(t)
<
\lambda^{DN}_3(t) \quad \text{for }t\in(-1,0),
    \end{align*}
and the proof is concluded.
\end{proof}


\section{Unique nodal junction point for second eigenfunctions}\label{s:trick}

In this section we address the question of uniqueness of the nodal junction point for second eigenfunctions at the junction point between the two boundary conditions. We recall that this point is denoted by $P_t$. To start with, by the special geometry of the domain involved, if \(u \in H^1(D^+)\) we use the polar coordinates centered at the origin $x=\rho\cos\theta,\ y=\rho\sin\theta$, with $\theta\in[0,\pi]$ and set
\[
v(\rho,\theta)=\partial_\theta u(\rho\cos\theta,\rho\sin\theta)=-y\partial_x u + x\partial_y u.
\]

Before considering the angular derivative and the key role it is going to play in our argument, let us point out that asymptotics \eqref{eq:asym} holds true locally uniformly in $\overline{\R^2_+}
\setminus\{0\}$, in particular we have a uniform control on the remainders. This is the content of Lemma \ref{lem:junction-derivative-bounds} and Remark \ref{rem:corner-regularity}.
\begin{lemma}\label{lem:junction-derivative-bounds}
Let $t\in(-1,1)$ and let $u$ be a nontrivial eigenfunction
of either problem in \eqref{eq:dnnd}.
If, for some $m\in\mathbb N$,
\[
\operatorname{ord}_{P_t}(u)\ge\frac{2m+1}{2},
\]
then there exist $\delta>0$ and $C>0$ such that
\[
|D^k u(x)|
\le C|x-P_t|^{\frac{2m+1}{2}-k},
\qquad k=0,1,2,
\]
for every
$x\in(B_\delta(P_t)\cap\overline{D^+})\setminus\{P_t\}$.
Here $D^k u$ denotes the Cartesian derivatives of order $k$,
with $D^0u=u$.
\end{lemma}
\begin{proof}
Set $\alpha=(2m+1)/2$.
By \cite[Theorem~2.1]{FallFelliFerreroNiang2019},
the assumption on the vanishing order implies
\[
|u(x)|\le C|x-P_t|^\alpha
\]
uniformly up to the flat boundary near $P_t$.
For sufficiently small $r>0$, define
\[
v_r(z):=r^{-\alpha}u(P_t+rz),
\qquad
A:=\left\{
z\in\overline{\mathbb R^2_+}:
\frac12<|z|<2
\right\}.
\]
Then $\|v_r\|_{L^\infty(A)}$ is bounded independently of $r$,
and
\[
(-\Delta-r^2\lambda)v_r=0
\qquad\text{in }A\cap\mathbb R^2_+,
\]
where $\lambda$ is the eigenvalue associated with $u$.
Near each flat boundary point of $A$, extend $v_r$ oddly
across the Dirichlet portion and evenly across the Neumann
portion. These extensions satisfy the same equation.
Interior elliptic estimates and a finite covering of
\[
K:=\{z\in\overline{\mathbb R^2_+}:|z|=1\}
\]
therefore give
\[
\sup_{z\in K}|D^k v_r(z)|\le C,
\qquad k=0,1,2,
\]
with $C$ independent of sufficiently small $r$.
Since
\[
D^k v_r(z)=r^{k-\alpha}D^k u(P_t+rz),
\]
the conclusion follows.
\end{proof}
\begin{remark}\label{rem:corner-regularity}
At the corner points $(\pm1,0)$, the opening is $\pi/2$:
the corner exponents are $2j$ for $j\ge1$ or $2j+1$ for $j\ge0$, according to the boundary conditions. Respectively, odd or even reflection across
the diameter reduces the problem locally to a homogeneous
Dirichlet problem on the smooth circular boundary;
hence $u$ belongs to $C^\infty$ up to the boundary, in a neighborhood of each corner.
\end{remark}

\begin{remark}\label{r:h1}
It is worthwhile to recall that the latter $v$ is not an $H^1$-function, in general, when $t\neq0$. 
Denote \(P_t=(t,0)\) and let \((r,\varphi)\) denote polar coordinates
centered at \(P_t\).
As already mentioned, by standard separation of variables around $P_t$ the local expansion of an eigenfunction has the form
\[
u(r,\varphi)
=
c_1 r^{1/2}\Phi_1(\varphi)
+
c_2 r^{3/2}\Phi_2(\varphi)
+
o(r^{3/2}) \quad \text{as }r\to0,
\]
uniformly with respect to $\varphi\in[0,\pi]$, being $c_1,c_2\in\R$ depending on $t$. 
Since the angular derivative \(\partial_\theta\) is taken with respect to
polar coordinates centered at the origin, for \(t\neq0\) one has locally
\[
\partial_\theta
=
t\,\partial_y+\partial_\varphi.
\]
This can be seen easily introducing the shifted coordinates $\xi=x-t$ and $\eta=y$. In this case $u_\xi=u_x$ and $u_\eta=u_y$, and 
\[
v=\partial_\theta u=-\eta u_\xi+(t+\xi)u_\eta = t u_\eta - \eta u_\xi + \xi u_\eta = t u_\eta + \partial_\varphi u.
\]
Consequently, due to the presence of $t u_\eta$, differentiation of the leading term
\(r^{1/2}\Phi_1(\varphi)\) (if present) produces a contribution of order $O(r^{-1/2})$ for which in general
\(\partial_\theta u\notin H^1(D^+)\).
On the contrary, if
$u(r,\varphi)=O(r^{3/2})$,
by Lemma \ref{lem:junction-derivative-bounds} $|\partial_\theta u|=O(r^{1/2})$ and  $\partial_\theta u\in H^1(D^+)$ by local elliptic regularity applied to $u$ and its even or odd reflection across the diameter.
Therefore, the vanishing of the \(r^{1/2}\)-coefficient is precisely what
removes the obstruction to the \(H^1\)-regularity of
\(v=\partial_\theta u\) at junction points when $t\neq0$.
\end{remark}

Whenever $v\in H^1(D^+)$ we find out that if $u$ is a solution to a Neumann--Dirichlet problem, 
then the angular derivative is a solution to the corresponding Dirichlet--Neumann problem, with swapped boundary conditions on the diameter. More precisely, let us state the following result.  

\begin{lemma}\label{l:trick}
    Let \(u \in H^1(D^+)\) be a solution to the following Neumann--Dirichlet problem 
\begin{equation}\label{eq:ndu}
\begin{cases}
-\Delta u=\lambda u & \text{in }D^+,\\
u=0 & \text{on }\partial^+ D^+ \cup\Gamma_D^t,\\
\partial_\nu u=0 & \text{on }\Gamma_N^t.
\end{cases}    
\end{equation}
If $v:=\partial_\theta u\in H^1(D^+)$ then it is a solution to
\begin{equation}\label{eq:swapndu}
\begin{cases}
-\Delta v=\lambda v & \text{in }D^+,\\
v=0 & \text{on }\partial^+ D^+ \cup\Gamma_N^t,\\
\partial_\nu v=0 & \text{on }\Gamma_D^t,
\end{cases}    
\end{equation} 
for the same $\lambda$ as in \eqref{eq:ndu}. The same holds true exchanging the boundary conditions between $u$ and $v$.

In particular, if $\operatorname{ord}_{P_t}(u)=:\alpha\ge\frac{3}{2}$, then $v\in H^1(D^+)$ and
\[
\operatorname{ord}_{P_t}(v) = 
\begin{cases}
\alpha-1 & \text{if }t\neq0 \\
\alpha & \text{if }t=0.
\end{cases}
\]
\end{lemma}
\begin{proof}
We show the Neumann--Dirichlet, the converse one following by the change of variable $t\mapsto-t$. 
By regularity, the chain rule yields 
\begin{equation}\label{eq:def_v}
v=-y\partial_x u+x\partial_y u,  
\end{equation}
and
\[
-\Delta v
=
-\Delta(\partial_\theta u)
=
-\partial_\theta(\Delta u)
=
\partial_\theta(-\Delta u)
=
\partial_\theta(\lambda u)
=
\lambda \partial_\theta u
=
\lambda v \qquad\text{in }D^+.
\]
Concerning the boundary conditions, we immediately see that $v=0$ on $\partial^+ D^+ $. On the diameter we have 
\(\partial_\nu u=-\partial_y u\).
Since $u_y=0$ on $\Gamma_N^t$, then 
\[
v=-y \partial_x u+x \partial_y u=0
\qquad\text{on }\Gamma_N^t.
\]
On $\Gamma_D^t$ the function $u=0$ and then $u_x=0$ and $u_{xx}=0$ as well. By \eqref{eq:def_v} we have 
\[
\partial_y v=-\partial_x u-y\partial_{xy}u+x\partial_{yy}u=x(\partial_{xx} u+\partial_{yy} u)=x(-\lambda u)=0 \quad \text{on }\Gamma_D^t,
\]
which means \(\partial_\nu v=0\) on $\Gamma_D^t$. 

The above boundary identities are understood away from $P_t$.
Since $v\in H^1(D^+)$, the Dirichlet conditions imply that
$v\in H_t^{DN}$. Moreover, integration by parts (recall Remark \ref{rem:corner-regularity}) yields
\[
\int_{D^+}\nabla v\cdot\nabla\zeta\,dx
=
\lambda\int_{D^+}v\zeta\,dx
\]
for every $\zeta\in H_t^{DN}$ vanishing in a neighborhood of $P_t$.
By a standard logarithmic cut-off argument, such test functions are dense in $H_t^{DN}$ with respect to the
$H^1(D^+)$ norm, 
therefore the identity holds for
every $\zeta\in H_t^{DN}$, proving that $v$ is a weak solution
of \eqref{eq:swapndu}.

Finally, let $\alpha:=\operatorname{ord}_{P_t}(u)\geq\frac32$ and argue as in Remark
\ref{r:h1}. Since $u$ is smooth up to the boundary away from $P_t$ (by reflection and Remark
\ref{rem:corner-regularity}), while near $P_t$ Lemma
\ref{lem:junction-derivative-bounds} gives
$|\nabla v|\leq C|x-P_t|^{\alpha-2}\leq C|x-P_t|^{-1/2}$, we have $v\in H^1(D^+)$.
Moreover, writing $\partial_\theta=t\,\partial_y+\partial_\varphi$ as in Remark
\ref{r:h1}, \eqref{eq:asym} yields, in $C^1_{\text{loc}}(\overline{\R^2_+}\setminus\{0\})$,
\begin{equation}\label{eq:limitprofiles}
\varepsilon^{-(\alpha-1)}v(P_t+\varepsilon z)\to t\,\partial_y\Psi \quad\text{if }t\neq0,
\qquad
\varepsilon^{-\alpha}v(\varepsilon z)\to\partial_\varphi\Psi \quad\text{if }t=0.
\end{equation}
Indeed, setting $w_\varepsilon(z):=\varepsilon^{-\alpha}u(P_t+\varepsilon z)$, the chain rule gives
\(\varepsilon^{-(\alpha-1)}v(P_t+\varepsilon z)
=t\,\partial_{z_2}w_\varepsilon(z)
+\varepsilon\,\partial_\varphi w_\varepsilon(z).\)
Here $\partial_\varphi=-z_2\partial_{z_1}+z_1\partial_{z_2}$
acts on the rescaled variable, and the second term tends to zero
by the local $C^1$ convergence.
Both limits in \eqref{eq:limitprofiles} are nontrivial homogeneous profiles of the swapped problem, of
degree $\alpha-1$ and $\alpha$ respectively, 
whence the claim.
\end{proof}

By virtue of Lemma \ref{l:trick}, we can establish the simplicity of the second eigenbranches of problems in  \eqref{eq:dnnd}.

\begin{proposition}\label{p:simplicity-second}
The second eigenvalues
$\lambda_2^{ND}(t)$ and $\lambda_2^{DN}(t)$ are simple for any $t\in(-1,1)$.
\end{proposition}
\begin{proof}
As already pointed out, by the symmetry of the disk,
$\lambda_j^{DN}(t)=\lambda_j^{ND}(-t)$ for any $j\geq 1$ and the corresponding eigenspaces have the same dimension. It is therefore enough to prove the simplicity of $\lambda_2^{ND}(t)$.
For the sake of clarity, we set
\[
\lambda:=\lambda_2^{ND}(t),
\qquad
E_\lambda(t):=\ker(-\Delta_t^{ND}-\lambda).
\]
Assume by contradiction that $\dim E_\lambda(t)\geq 2$.
In a neighborhood of $P_t$, every $u\in E_\lambda(t)$ admits an expansion of the form
\[
u(r,\varphi)
=
c_1(u)\,r^{1/2}\sin\frac{\varphi}{2}
+
O(r^{3/2})
\quad \text{as } r\to0,
\]
where the coefficient $c_1(u)$
depends linearly on $u$.
Since $\dim E_\lambda(t)\geq2$, by linear combination we can find
$u\in E_\lambda(t)\setminus\{0\}$ such that $c_1(u)=0$.
Hence this function
\[
u(r,\varphi)=O(r^{3/2})
\qquad\text{as }r\to0.
\]
By Lemma~\ref{l:trick}, this implies that
\[
v:=\partial_\theta u\in H^1(D^+),
\]
where $\theta$ denotes the angular variable in polar coordinates centered at the origin. Lemma~\ref{l:trick} then shows that $v$ is an eigenfunction of the Dirichlet--Neumann problem with the same eigenvalue $\lambda$, namely
\[
-\Delta v=\lambda v
\quad\text{in }D^+,
\]
with the boundary conditions swapped with respect to the problem solved by $u$, with the same junction point $P_t$.
Moreover, by Lemma \ref{l:trick}, $\operatorname{ord}_{P_t}(v)=\alpha-1$, and in particular $v\not\equiv0$. Consequently,
\[
\lambda_2^{ND}(t)=\lambda\in\sigma_{DN}(t).
\]
By Proposition~\ref{p:intersection}, this is possible only for $t=0$. By \eqref{eq:eigenv2}
$\lambda_2^{ND}(0)=j_{3/2,1}^2$, which corresponds to the unique pair $(n,m)=(1,1)$, and the associated angular eigenspace is one-dimensional. Hence also $\lambda_2^{ND}(0)$ is simple and this concludes the proof.
\end{proof}

We are now in position to prove our main result.

\begin{proof}[Proof of Theorem \ref{t:uniquetriplepoint}]
    Suppose by contradiction that there exists a point $P=(t,0)$ with $t\neq 0$ such that the eigenfunction $u_t$ to problem \eqref{eq:ndu} has a nodal junction point at $P$. Then, by Lemma 
\ref{l:trick}, the function $v=\partial_\theta u$ is a nontrivial $H^1$-solution to the problem \eqref{eq:swapndu}, as Lemma \ref{l:trick} shows. But this contradicts  Proposition \ref{p:intersection}, so that the only possible case is $t=0$. We then invoke the second part of Proposition \ref{p:intersection} to conclude the proof. 
\end{proof}

\section{Unique critical point for the second eigenbranches}\label{sec:second_branch}

In this section we extend our attention to the full second eigenbranches, seen as functions of the free parameter $t$. We show that having a unique nodal junction point for the second eigenfunction implies the existence of a unique critical point for the corresponding eigenbranch. It will be in fact at $t=0$, where the associated eigenfunctions show a nodal junction point.

To start with, let us recall that, by simplicity and using the diffeomorphism $\Phi_s: D^+\to D^+$ introduced in Lemma \ref{l:continuity1}, the classical Kato's perturbation theory (see \cite[Chapter VII, Section 4]{kato}) yields a local eigenpair branch such that
\(s\mapsto\bigl(\lambda(t+s),u_{t+s}\circ\Phi_s\bigr)\)
is differentiable with values in \(\mathbb{R}\times H^1(D^+)\) (see also the proof of Lemma \ref{l:shapeder} below).
 
Thanks to Proposition \ref{p:simplicity-second}, the general strategy to prove Theorem \ref{t:uniquecriticalpoint} is relating the first derivative of any simple eigenvalue branch to the coefficient $c_1(t)$ of order $\frac12$ in the expansion of any corresponding eigenfunction at $P_t=(t,0)$. Invoking Theorem \ref{t:uniquetriplepoint} will conclude the proof of Theorem \ref{t:uniquecriticalpoint} involving the second eigenbranch.
To achieve the relation between $c_1(t)$ and the first derivative of a simple eigenbranch, we proceed in several steps. The first consists in directly computing the first derivative with respect to $t$, after reformulating the problem in terms of fixed functional spaces that do not depend on $t$.

\begin{lemma}\label{l:shapeder}
Let $t\in(-1,1)$ and suppose that $\lambda(t)$ is a simple eigenvalue of one of the problems in \eqref{eq:dnnd}, with an associated eigenfunction $u_t$, normalized in $L^2(D^+)$. Let the field 
$X$ be defined as in \eqref{eq:campo}. Then the following shape derivative holds true
\[
{
\lambda'(t)
=
\int_{D^+}
\left[
(\operatorname{div}X)
\bigl(|\nabla u|^2-\lambda(t)u^2\bigr)
-
2(DX\nabla u)\cdot\nabla u
\right]dx.
}
\]
\end{lemma}
\begin{proof}
For concreteness, we take into account the Dirichlet--Neumann problem, being the other case completely analogous. Let \(X\) be the vector field introduced in the proof of Lemma \ref{l:continuity1} and let
\[
\Phi_s(x)=x+sX(x).
\]
Then $\Phi_s$ is a diffeomorphism of $D^+$ onto itself and moves the junction point from $P_t=(t,0)$ to $P_{t+s}=(t+s,0)$.
Set
\[
\lambda_s:=\lambda(t+s),\qquad u_s:=u_{t+s},    \qquad
w_s(x):=u_s(\Phi_s(x)).
\]
In this way $w_s\in H^{DN}_{t}$, the fixed energy space corresponding to the junction point $P_t$.
Recalling the notation in Lemma \ref{l:continuity1}, in particular that 
\[
J_s:=|\det D\Phi_s|,
\qquad
A_s:=J_s\,D\Phi_s^{-1}D\Phi_s^{-T},
\]
by the change of variables $y=\Phi_s(x)$, the normalization condition becomes
\begin{equation}\label{eq:normalization}
    \int_{D^+}J_s w_s^2\,dx=1,
\end{equation}
whereas the weak formulation of the eigenvalue problem reads
\[
\int_{D^+} A_s\nabla w_s\cdot\nabla\phi\,dx
=
\lambda_s\int_{D^+}J_s w_s\phi\,dx \quad \text{for any }\phi\in H^{DN}_t.
\]
In particular, taking $\phi=w_s$ and using the normalization,
\begin{equation}\label{eq:lambdas}
    \lambda_s
=
\int_{D^+}A_s\nabla w_s\cdot\nabla w_s\,dx.
\end{equation}
Since
$D\Phi_s=I+sDX$,
we have
\[
\left.\frac{d}{ds}J_s\right|_{s=0}
=
\operatorname{tr}(DX)
=
\operatorname{div}X \qquad
\left.\frac{d}{ds}D\Phi_s^{-1}\right|_{s=0}=-DX,
\qquad
\left.\frac{d}{ds}D\Phi_s^{-T}\right|_{s=0}=-DX^T,
\]
and therefore
\[
\left.\frac{d}{ds}A_s\right|_{s=0}
=
(\operatorname{div}X)I-DX-DX^T.
\]
Let us now denote
\[
\dot w_0:=\left.\frac{d}{ds}w_s\right|_{s=0}.
\]
Differentiating the identity \eqref{eq:lambdas}
at $s=0$, we obtain
\[
\lambda'(t)
=
\int_{D^+}
\left[
(\operatorname{div}X)I-DX-DX^T
\right]
\nabla w_0\cdot\nabla w_0\,dx
+
2\int_{D^+}\nabla w_0\cdot\nabla\dot w_0\,dx.
\]
On the other hand, differentiating \eqref{eq:normalization} at $s=0$ gives
\begin{equation}\label{eq:derszero}
0=
\int_{D^+}(\operatorname{div}X)w_0^2\,dx
+
2\int_{D^+}w_0\dot w_0\,dx.    
\end{equation}
Since $\dot w_0\in H^{DN}_t$, it can be used as a test function in the weak eigenvalue equation at $s=0$, yielding
\[
\int_{D^+}\nabla w_0\cdot\nabla\dot w_0\,dx
=
\lambda(t)\int_{D^+}w_0\dot w_0\,dx.
\]
Hence by \eqref{eq:derszero}
\[
2\int_{D^+}\nabla w_0\cdot\nabla\dot w_0\,dx
=
-\lambda(t)\int_{D^+}(\operatorname{div}X)w_0^2\,dx.
\]
Substituting this identity in the previous expression for $\lambda'(t)$, and observing that
\[
(DX\nabla w_0)\cdot\nabla w_0
=
(DX^T\nabla w_0)\cdot\nabla w_0
\]
being scalar values, and recalling that $w_0=u$
we finally obtain the thesis.
\end{proof}

\begin{lemma}\label{l:div}
Let $\eps>0$ be such that $D^+_\eps:=D^+\setminus B_\eps((t,0))$. Then in $D^+_\eps$
    \[
{
\operatorname{div}\!\left(
X(|\nabla u|^2-\lambda u^2)
-
2(X\cdot\nabla u)\nabla u
\right)
=
(\operatorname{div}X)
\bigl(|\nabla u|^2-\lambda u^2\bigr)
-
2\sum_{i,j=1}^2
\partial_iX_j\,\partial_i u\,\partial_j u.
}
\]
\end{lemma}
\begin{proof}
For the sake of simplicity, set $q:=|\nabla u|^2-\lambda u^2$.
Then
\begin{equation}\label{eq:div}
\operatorname{div}\!\left(
Xq-2(X\cdot\nabla u)\nabla u
\right)
=
(\operatorname{div}X)q
+
X\cdot\nabla q
-
2\nabla(X\cdot\nabla u)\cdot\nabla u
-
2(X\cdot\nabla u)\Delta u.    
\end{equation}
Since
\(
\nabla q
=
\nabla(|\nabla u|^2)-2\lambda u\nabla u,
\)
we have
\[
X\cdot\nabla q
=
2\sum_{i,j=1}^2 X_j\,\partial_i u\,\partial_{ij}u
-
2\lambda u(X\cdot\nabla u)
\quad \text{and} \quad 
\partial_i(X\cdot\nabla u)
=
\sum_{j=1}^2
\left(
\partial_iX_j\,\partial_j u
+
X_j\,\partial_{ij}u
\right),
\]
and therefore
\[
\nabla(X\cdot\nabla u)\cdot\nabla u
=
\sum_{i,j=1}^2
\partial_iX_j\,\partial_i u\,\partial_j u
+
\sum_{i,j=1}^2
X_j\,\partial_{ij}u\,\partial_i u.
\]
Substituting the latter identities into \eqref{eq:div}, the terms containing
$\partial_{ij}u$ cancel, and we obtain
\[
\begin{aligned}
\operatorname{div}\!\left(
X(|\nabla u|^2-\lambda u^2)
-
2(X\cdot\nabla u)\nabla u
\right)
 &=
(\operatorname{div}X)
\bigl(|\nabla u|^2-\lambda u^2\bigr)
-
2\sum_{i,j=1}^2
\partial_iX_j\,\partial_i u\,\partial_j u
\\
&\quad
-
2(X\cdot\nabla u)(\lambda u+\Delta u).
\end{aligned}
\]
Since $u$ satisfies
\(
-\Delta u=\lambda u,
\)
the last term vanishes and the lemma is proved.
\end{proof}

\begin{proposition}\label{p:shapeder}
    Under the same assumptions as in Lemma \ref{l:shapeder}, let $u_t$ be an eigenfunction to the Neumann--Dirichlet problem in \eqref{eq:dnnd} with the following local expansion around $(t,0)$ 
   \[
u_t(r,\varphi)
=
c_1(t)\,r^{1/2}\sin\frac{\varphi}{2}
+
o(r^{1/2}) \quad \text{as }r\to0.
\]
Then
\[
{
\lambda'(t)
=
-\frac{\pi}{4}c_1(t)^2.
}
\]

On the other hand, if $u_t$ is an eigenfunction for the Dirichlet--Neumann problem in \eqref{eq:dnnd} with the following local expansion around $(t,0)$ 
   \[
u_t(r,\varphi)
=
c_1(t)\,r^{1/2}\cos\frac{\varphi}{2}
+
o(r^{1/2}) \quad \text{as }r\to0,
\]
then
\[
{
\lambda'(t)
=
\frac{\pi}{4}c_1(t)^2.
}
\]

In particular, in any case 
\( \lambda'(t)=0 \) if and only if \(
c_1(t)=0. \)
\end{proposition}
\begin{proof}
We show the argument only for the Neumann--Dirichlet problem, being the Dirichlet--Neumann case completely analogous. In view of Lemmas \ref{l:shapeder} and \ref{l:div} we apply the divergence theorem in
$D_\varepsilon^+$. To simplify the notation we write just $u$ in place of $u_t$ throughout the proof. Hence
\begin{equation}\label{eq:lambda'boundary}
\begin{aligned}
\lambda'(t)
=
\lim_{\varepsilon\to0}
\int_{\partial D_\varepsilon^+}
\bigg[
&(X\cdot\nu)
\bigl(|\nabla u|^2-\lambda u^2\bigr)
-2(X\cdot\nabla u)\partial_\nu u
\bigg]\,ds.
\end{aligned}    
\end{equation}
Let us denote
\[
S_\varepsilon^+(P_t)
:=
\partial B_\varepsilon((t,0))\cap D^+
\]
so that 
$\partial D_\varepsilon^+ = \partial^+ D^+  \cup \Gamma_N^t \cup \Gamma_D^t \cup S_\varepsilon^+$ and analyze each part of the boundary. By construction,
$X=0$ in a neighborhood of $\partial^+ D^+ $, and therefore
there is no contribution from $\partial^+ D^+ $.
On the flat part, the vector field $X$ is tangent to the diameter, so that
\[ X\cdot\nu=0 \quad \text{on }\Gamma_N^t \cup \Gamma_D^t.\]
On $\Gamma_N^t$ we have $\partial_\nu u=0$, and thus $\Gamma_N^t$ does not give any contribution in the integral. On the other hand, on $\Gamma_D^t$ one has $u=0$.
Therefore the tangential derivative of $u$ vanishes,
\[
\partial_\tau u=0 \quad \text{on }\Gamma_D^t,
\]
and, since $X$ is tangent to the boundary,
the contribution from $\Gamma_D^t$ vanishes as well.
Thus only the inner semicircle $S_\varepsilon^+$ remains. Since $X=e_1$ in a neighborhood of $(t,0)$, while the outer unit
normal to $D_\varepsilon^+$ on $S_\varepsilon^+$ is $-e_r$, if $\eps$ is small enough we have
\[
X\cdot\nu=-\cos\varphi,
\qquad
\partial_\nu u=-\partial_r u,
\qquad
X\cdot\nabla u=\partial_x u
\quad \text{on }S_\varepsilon^+,
\]
being $(r,\varphi)$ the polar coordinates centered at $(t,0)$, with
$\varphi \in [0,\pi]$.
Consequently, \eqref{eq:lambda'boundary} becomes
\begin{equation}\label{eq:lambda'2}
\lambda'(t)
=
-\lim_{\varepsilon\to0}
\int_{S_\varepsilon^+}
\left[
\bigl(|\nabla u|^2-\lambda u^2\bigr)\cos\varphi
-
2u_r u_x
\right]\,ds.    
\end{equation}
We now use the local expansion of $u$ at the Dirichlet--Neumann junction. Equation \eqref{eq:asym}
implies that remainders are controlled uniformly with respect to $\varphi\in[0,\pi]$. 
Therefore
\begin{equation}\label{eq:uruphi}
u_r
=
\frac{c_1(t)}{2}r^{-1/2}\sin\frac{\varphi}{2}
+
o(r^{-1/2}),
\qquad 
\frac1r u_\varphi
=
\frac{c_1(t)}{2}r^{-1/2}\cos\frac{\varphi}{2}
+
o(r^{-1/2}),    
\end{equation}
so that
\begin{equation}\label{eq:nablau}
|\nabla u|^2
=
u_r^2+\frac1{r^2}u_\varphi^2
=
\frac{c_1(t)^2}{4r}
+
o(r^{-1}).
\end{equation}
Moreover, recalling $x=t+r\cos\varphi$ and $y=r\sin\varphi$, by the chain rule we have
\begin{equation}\label{eq:ur}
\begin{aligned}
u_x
=
u_r\cos\varphi
-
\frac1r u_\varphi\sin\varphi
&=
\frac{c_1(t)}{2\sqrt r}
\left(
\sin\frac{\varphi}{2}\cos\varphi
-
\cos\frac{\varphi}{2}\sin\varphi
\right)
+
o(r^{-1/2})
\\
&=
-\frac{c_1(t)}{2\sqrt r}
\sin\frac{\varphi}{2}
+
o(r^{-1/2}).
\end{aligned}
\end{equation}
Since $u=O(r^{1/2})$, the term $\lambda u^2$ is $O(r)$ and hence does not
contribute to the limit in \eqref{eq:lambda'2}. Combining \eqref{eq:uruphi},\eqref{eq:nablau}, \eqref{eq:ur}, we get
\begin{equation}\label{eq:lambda'integral}
\bigl(|\nabla u|^2-\lambda u^2\bigr)\cos\varphi
-
2u_r u_x
=
\frac{c_1(t)^2}{4r}\cos\varphi
+
\frac{c_1(t)^2}{2r}\sin^2\frac{\varphi}{2}
+
o(r^{-1})
=
\frac{c_1(t)^2}{4r}
+
o(r^{-1})
\end{equation}
where in the last equality we used 
$
2\sin^2\frac{\varphi}{2}=1-\cos\varphi.
$
Finally, on $S_\varepsilon^+$ we have $r=\varepsilon$ and
\[
ds=\varepsilon\,d\varphi,
\qquad
0<\varphi<\pi.
\]
Therefore, by \eqref{eq:lambda'2} and \eqref{eq:lambda'integral},
\[
\lambda'(t)
=
-\lim_{\varepsilon\to0}
\int_0^\pi
\left(
\frac{c_1(t)^2}{4\varepsilon}
+
o(\varepsilon^{-1})
\right)
\varepsilon\,d\varphi
=
-\frac{\pi}{4}c_1(t)^2,
\]
concluding the proof.
\end{proof}

\begin{proof}[Proof of Theorem \ref{t:uniquecriticalpoint}]
    It is a straightforward consequence of Theorem \ref{t:uniquetriplepoint} and Proposition \ref{p:shapeder}.
\end{proof}

We can also derive the following property of the first eigenvalue, which complements the results contained in \cite{Abatangelo2019}.
\begin{corollary}
The first eigenvalue branches have no critical points in $(-1,1)$.
More precisely,
\[
(\lambda_1^{ND})'(t)<0,
\qquad
(\lambda_1^{DN})'(t)>0
\qquad \text{for every }t\in(-1,1).
\]
\end{corollary}

\begin{proof}
We consider the Neumann--Dirichlet problem, the other case
being analogous. The first eigenvalue $\lambda_1^{ND}(t)$
is simple, and its associated eigenfunction $u_t$ can be
chosen strictly positive in $D^+$, by the variational
characterization and the strong maximum principle. Consequently, the vanishing order of $u_t$ at $P_t$
must be $1/2$. Indeed, any higher vanishing order would
produce a sign-changing angular profile in the local
expansion, contradicting the positivity of $u_t$.
Thus the coefficient $c_1(t)$ of the leading $r^{1/2}$
term is nonzero. Moreover, by Proposition \ref{p:shapeder},
\[
(\lambda_1^{ND})'(t)
=-\frac{\pi}{4}c_1(t)^2<0.
\]
The Dirichlet--Neumann case follows in the same way.
\end{proof}

\section{Higher eigenvalues}\label{s:higher}

The previous argument is peculiar to the first two eigenvalues and 
does not extend to higher indices. Indeed, at $t=-1$, the Dirichlet--Neumann spectrum contains, in addition to the Dirichlet eigenvalues, the radial eigenvalues \(j_{0,m}^2\):
\[
\sigma_{ND}(-1)=\{j_{n,m}^2:n\ge1,\ m\ge1\},
\qquad
\sigma_{DN}(-1)=\{j_{n,m}^2:n\ge0,\ m\ge1\},
\]
where \(j_{n,m}\) denotes the \(m\)-th positive zero of the Bessel function \(J_n\).
By Bourget's hypothesis, proved by Siegel, Bessel functions
of distinct nonnegative integer orders have no common positive
zeros; see \cite[\S15.28, pp.~484--485]{Watson}.
Thus these spectral levels are pairwise distinct, and the
Neumann--Dirichlet spectrum is obtained by deleting the radial
levels $j_{0,m}^2$ from the Dirichlet--Neumann spectrum.
The first four Dirichlet--Neumann eigenvalues at $t=-1$ are
\[
j_{0,1}^2<j_{1,1}^2<j_{2,1}^2<j_{0,2}^2.
\]
Hence, for every $j\ge3$, at least two of the first $j+1$
Dirichlet--Neumann eigenvalues are radial. Consequently,
at most $j-1$ Neumann--Dirichlet eigenvalues do not exceed
$\lambda^{DN}_{j+1}(-1)$, which gives
\[
\lambda^{DN}_{j+1}(-1)<\lambda^{ND}_j(-1).
\]
At $t=0$, symmetry and separation of variables give
\[
\sigma_{ND}(0)=\sigma_{DN}(0)
=\{j_{n+1/2,m}^2:n\ge0,\ m\ge1\};
\]
see the proof of Proposition~\ref{p:intersection}.
These eigenvalues are simple, since Bessel functions of
distinct positive half-integer orders have no common positive
zeros, see \cite[Section 15.28]{Watson}.
Therefore,
\[
\lambda^{ND}_j(0)=\lambda^{DN}_j(0)
<\lambda^{DN}_{j+1}(0).
\]
By continuity, for every $j\ge3$ there exists
$t_j^*\in(-1,0)$ such that
\[
\lambda^{ND}_j(t_j^*)=\lambda^{DN}_{j+1}(t_j^*).
\]
This point is unique because $\lambda^{ND}_j$ is strictly
decreasing and $\lambda^{DN}_{j+1}$ is strictly increasing.
Thus the additional radial levels at $t=-1$ force
intersections between eigenbranches with different indices.

In general, for higher eigenvalues we can reach an analytic relation between nodal junction points for eigenfunctions and intersection points of eigenbranches. It is stated in Theorem \ref{t:higher}.
\begin{proof}[Proof of Theorem \ref{t:higher}]
Assume first that $\lambda \in \sigma_{ND}(t)\cap\sigma_{DN}(t)$. Then there exist $u\in E_\lambda(t)\setminus\{0\}$ and $w\in F_\lambda(t)\setminus\{0\}$.
    Let \(P_t=(t,0)\), \(t\neq 0\), let \((r,\varphi)\) be polar coordinates centered at \(P_t\), 
    and let us write, in a neighborhood of $P_t$,
$$
u(r,\varphi)
=
c\,r^{1/2}\sin\frac{\varphi}{2}
+
o(r^{1/2}) \quad
w(r,\varphi)
=
d\,r^{1/2}\cos\frac{\varphi}{2}
+
o(r^{1/2}) \quad \text{as }r\to0.
$$
Here and in what follows, the remainder is uniform in $\varphi\in[0,\pi]$. 
Since $\partial_\theta=t\,\partial_y+\partial_\varphi$ (see Remark \ref{r:h1}), by 
\eqref{eq:asym} we have, setting \(v=\partial_\theta u\),
$$
v(r,\varphi)
=
\frac{tc}{2}r^{-1/2}\cos\frac{\varphi}{2}
+
o(r^{-1/2}).
$$

We have already seen in Section \ref{s:trick} that if $u$ is a solution to a Neumann--Dirichlet eigenvalue problem in \eqref{eq:dnnd}, then its partial derivative $v=\partial_\theta u$ is a solution to the Dirichlet--Neumann problem with swapped boundary conditions on the diameter, at least away from the point $P_t$.
Consider $\eps>0$ sufficiently small such that
$$
D^+_\varepsilon
:=
D^+\setminus\overline{B_\varepsilon(P_t)} \subset D^+.
$$
By the second Green Identity we have
\begin{equation}\label{eq:lambda-mu}
0=
\int_{\partial D_\varepsilon(P_t)^+}
\left(
w\partial_\nu v-v\partial_\nu w
\right)\,ds=
\int_{\partial B_\varepsilon(P_t)\cap D^+}
\left(
w\partial_\nu v-v\partial_\nu w
\right)\,ds    
\end{equation}
for any $\eps$ small enough,
because $v,w$ are solutions to the eigenvalue problem with the same boundary conditions. 
On \(\partial B_\varepsilon(P_t)\cap D^+\), the outward normal to \(D^+_\varepsilon\) is \(-e_r\), so that \(\partial_\nu=-\partial_r\). Therefore,
$$
\partial_\nu v
=
\frac{tc}{4}r^{-3/2}\cos\frac{\varphi}{2}
+
o(r^{-3/2}),
\qquad
\partial_\nu w
=
-\frac {d}2r^{-1/2}\cos\frac{\varphi}{2}
+
o(r^{-1/2}).
$$
It follows that
$$
w\partial_\nu v-v\partial_\nu w
=
\frac{tcd}{2}\,r^{-1}\cos^2\frac{\varphi}{2}
+
o(r^{-1}).
$$
Since \(ds=\varepsilon\,d\varphi\) on \(\partial B_\varepsilon(P_t)\cap D^+\), we obtain
\begin{equation}\label{eq:limitboundary}
\lim_{\varepsilon\to0}
\int_{\partial B_\varepsilon(P_t)\cap D^+}
\left(
w\partial_\nu v-v\partial_\nu w
\right)\,ds
=
\frac{tcd}{2}
\int_0^\pi
\cos^2\frac{\varphi}{2}\,d\varphi=
\frac{\pi t}{4}\,cd.    
\end{equation}

By \eqref{eq:lambda-mu} and \eqref{eq:limitboundary}, since $t\neq0$ we obtain
\[
c(u)\,d(w)=0 \qquad\text{for every }u\in E_\lambda(t),\ w\in F_\lambda(t),
\]
where $c(u)$ and $d(w)$ denote the coefficients of the $r^{1/2}$-terms in the
expansions above, which depend linearly on $u$ and $w$, respectively.
Hence, if $c(u_0)\neq0$ for some $u_0\in E_\lambda(t)$, then $d\equiv0$ on
$F_\lambda(t)$, that is every $w\in F_\lambda(t)\setminus\{0\}$ has vanishing
order greater than or equal to $\frac32$; otherwise $c\equiv0$ on $E_\lambda(t)$
and the same holds for every $u\in E_\lambda(t)\setminus\{0\}$. Since both
eigenspaces are nontrivial, this proves the last part of the statement and, in
particular, that (i) implies (ii).

Conversely, assume (ii) and, without any loss of generality, let
\(u\in E_\lambda(t)\setminus\{0\}\) be such that
\(\operatorname{ord}_{P_t}(u)\ge\frac32\). By Lemma \ref{l:trick}, $\operatorname{ord}_{P_t}(v)=\alpha-1$, in particular $v\not\equiv0$, concluding the proof.
\end{proof}

\begin{corollary}\label{c:doublesimplicity}
    Under the same assumption  of Theorem \ref{t:higher},  assume in addition that
\[
\lambda=\lambda_j^{ND}(t)=\lambda_k^{DN}(t)
\]
is simple for both the Neumann–Dirichlet and the Dirichlet–Neumann problems. Then
\[
\lambda_j^{ND\,\prime}(t)=0
\qquad\text{or}\qquad
\lambda_k^{DN\,\prime}(t)=0.
\]

Conversely, if \(\lambda_j^{ND}(t)\) (\(\lambda_j^{DN}(t)\)) is simple and
\[
\lambda_j^{ND\,\prime}(t)=0 \quad (\lambda_j^{DN\,\prime}(t)=0),
\]
then
\[
\lambda_j^{ND}(t)\in \sigma_{DN}(t) \quad (\lambda_j^{DN}(t)\in \sigma_{ND}(t), \text{ respectively.}) 
\]
\end{corollary}
\begin{proof} 
Combine Proposition \ref{p:shapeder} and Theorem \ref{t:higher}.
\end{proof}

\begin{proof}[Proof of Theorem \ref{t:multiplicity}]
First, we recall that the coefficient \(c_1(u)\) of the leading \(r^{1/2}\)-term in the expansion at \(P_t\) depends linearly on \(u\in E_\lambda(t)\).
If \(\lambda\) is a multiple eigenvalue of the Neumann–Dirichlet problem, that is \(\dim E_\lambda(t)\geq2\), then there exists a nonzero \(u\in E_\lambda(t)\) such that \(c_1(u)=0\), and hence
\[
\operatorname{ord}_{P_t}(u)\geq \frac32.
\]
Therefore \(v=\partial_\theta u\in H^1(D^+)\), and Lemma \ref{l:trick} shows that \(v\) is a nontrivial eigenfunction of the Dirichlet–Neumann problem with the same eigenvalue \(\lambda\). Thus
\(\lambda\in\sigma_{DN}(t).\)

Assume now, without loss of generality, that
$u\in E_\lambda(t)\setminus\{0\}$ has a vanishing order
\(\alpha:=\operatorname{ord}_{P_t}(u)\ge m+\frac12.\)
Let $L:=\partial_\theta$. 
By Lemma~\ref{l:trick}, an induction shows that for any $q=0,\ldots,m$
\[
L^q u\in H^1(D^+),\qquad
\operatorname{ord}_{P_t}(L^q u)=\alpha-q
\]
and each $L^q u$ is an eigenfunction associated with $\lambda$,
belonging to $E_\lambda(t)$ for even $q$ and to $F_\lambda(t)$
for odd $q$.
Within each family, the functions are linearly independent because
their vanishing orders are distinct. Counting the even and odd
indices the proof is concluded.
\end{proof}

In particular, we can highlight the case in Corollary \ref{c:doublesimplicity}.

\begin{corollary}
Under the same assumptions as in Corollary \ref{c:doublesimplicity}, suppose in addition $t\neq0$. Then every associated nontrivial
eigenfunction $u$ satisfies
\[
\operatorname{ord}_{P_t}(u)\in\left\{\frac12,\frac32\right\}.
\]    
\end{corollary}

\begin{proof}[Proof of Theorem \ref{t:vanishing-orders}]
Let $S_E:=\{\operatorname{ord}_{P_t}u:\ u\in E_\lambda(t)\setminus\{0\}\}$.
As in the proof of Theorem \ref{t:multiplicity}, let $L:=\partial_\theta$.
By successively cancelling the scalar leading coefficients, there exists a basis $u_1,\ldots,u_m$ of $E_\lambda(t)$ with
distinct vanishing orders
\[
\alpha_1<\cdots<\alpha_m.
\]
Indeed, by \eqref{eq:asym} every nontrivial eigenfunction has a finite vanishing order, and two linearly
independent elements of $E_\lambda(t)$ having the same vanishing order admit a linear combination having a larger
one.
Since the order of any nontrivial linear combination is the
smallest order among its nonzero terms, we have
$S_E=\{\alpha_1,\ldots,\alpha_m\}$, 
in particular $S_E$ has exactly $m$ elements.
Since $t\neq0$ by assumption, Lemma~\ref{l:trick} shows that, if an eigenfunction $u$ has order $k+\frac12$,
its iterates $L^q u$ have orders
$k+\frac12-q$ for $q=0,\ldots,k$. They are alternating solutions to the two mixed problems in \eqref{eq:dnnd}.
The Green identity used in the proof of Theorem~\ref{t:higher} excludes
eigenfunctions of order $\frac12$ in both $E_\lambda(t)$ and
$F_\lambda(t)$ simultaneously. Thus, it must be $\alpha_{j+1}-\alpha_j\geq2$ and it is even for any $j=1,\ldots,m-1$. Indeed, if $\alpha_{j+1}-\alpha_j$ were odd, then, writing $\alpha_i=k_i+\frac12$, the functions $L^{k_j}u_j$ and $L^{k_{j+1}}u_{j+1}$ would have vanishing order $\frac12$, and they would belong one to $E_\lambda(t)$ and the other to $F_\lambda(t)$.
Suppose now that for a given $j$ it holds $\alpha_{j+1}-\alpha_j\geq 4$. Then $L^2 u_{j+1}\in E_{\lambda}(t)$ with vanishing order $\alpha_{j+1}-2 \in (\alpha_j,\alpha_{j+1})$, a contradiction with the fact that ${\alpha_1,\ldots,\alpha_m}$ are all and the only vanishing orders in $E_\lambda(t)$.
Finally, suppose by contradiction that $\alpha_1\geq 5/2$. In the same way as before, $L^2 u_1$ would have a vanishing order $\alpha_1-2<\alpha_1$, contradicting the minimality of $\alpha_1$. The Dirichlet--Neumann case is analogous.
\end{proof}

\begin{proof}[Proof of Corollary \ref{cor:higher-nodal-junctions}]
The existence and uniqueness of $t_j^*$ follows from
the argument at the beginning of Section \ref{s:higher}.
By Theorem~\ref{t:higher}, at least one of the two
corresponding eigenspaces contains a nontrivial eigenfunction
vanishing to order at least $3/2$ at $P_{t_j^*}$.
Thus this point is a nodal junction point.
Under the simplicity assumption, the last assertion follows
from Corollary~\ref{c:doublesimplicity}.
More precisely, Corollary~\ref{c:doublesimplicity} implies that at least one of the two derivatives vanishes.
On the other hand, they cannot both vanish: otherwise, by Proposition \ref{p:shapeder}, the two associated
eigenfunctions $u\in E_\lambda(t_j^*)$ and $w\in F_\lambda(t_j^*)$, where $\lambda$ denotes the common eigenvalue,
would both have vanishing order at least $\frac32$ at $P_{t_j^*}$. Then, by Lemma \ref{l:trick}, $\partial_\theta u$
would be a nontrivial element of $F_\lambda(t_j^*)$, hence a multiple of $w$, and
$\operatorname{ord}_{P_{t_j^*}}(w)=\operatorname{ord}_{P_{t_j^*}}(u)-1$; in the same way,
$\operatorname{ord}_{P_{t_j^*}}(u)=\operatorname{ord}_{P_{t_j^*}}(w)-1$, a contradiction.
\end{proof}

\section{The angular primitive and the structure of the eigenspaces}\label{s:primitive}

In this section we show that the angular derivative can be inverted, up to the obstruction $\ell_O$ defined in
\eqref{eq:ellO}, and we prove Theorems \ref{t:primitive} and \ref{t:structure}.

To start with, we notice that it is not restrictive to assume $t>0$. Indeed, let $R(x,y):=(-x,y)$. If $u$ is an
eigenfunction of the Neumann--Dirichlet (respectively, Dirichlet--Neumann) problem with junction point $P_t$, then
$u\circ R$ is an eigenfunction of the Dirichlet--Neumann (respectively, Neumann--Dirichlet) problem with junction
point $P_{-t}$, associated with the same eigenvalue; moreover,
\[
\operatorname{ord}_{P_{-t}}(u\circ R)=\operatorname{ord}_{P_t}(u),
\qquad
\ell_O(u\circ R)=\ell_O(u),
\qquad
\partial_\theta(u\circ R)=-(\partial_\theta u)\circ R.
\]
As a consequence, the statements of Theorems \ref{t:primitive} and \ref{t:structure} for $t$ and for $-t$ are
equivalent. For this reason, throughout this section we assume that
\[
t\in(0,1).
\]
In such a case $O$ belongs to the segment $(-1,t)\times\{0\}$, where the eigenfunctions of the Neumann--Dirichlet
problem satisfy the Neumann condition, while those of the Dirichlet--Neumann problem satisfy the Dirichlet one. Then
\eqref{eq:ellO} reads
\begin{equation}\label{eq:ellOplus}
\ell_O(u)=u(O)\quad\text{if }u\in E_\lambda(t),
\qquad\quad
\ell_O(u)=\int_0^t J_0\bigl(\sqrt{\lambda}\,x\bigr)\,\partial_y u(x,0)\,dx\quad\text{if }u\in F_\lambda(t).
\end{equation}
In what follows, $u$ denotes an eigenfunction of one of the problems in \eqref{eq:dnnd}, associated with the
eigenvalue $\lambda>0$. We will use repeatedly the fact that $u$ is smooth up to the boundary away from $P_t$ (by
reflection and Remark \ref{rem:corner-regularity}) and that, by \eqref{eq:asym} (see also Lemma
\ref{lem:junction-derivative-bounds}), there exists $C>0$ such that
\begin{equation}\label{eq:gradu}
|u(x)|\leq C|x-P_t|^{1/2}
\qquad\text{and}\qquad
|\nabla u(x)|\leq C|x-P_t|^{-1/2}
\qquad\text{for every }x\in\overline{D^+}\setminus\{P_t\}.
\end{equation}
Moreover, we use the polar coordinates $(\rho,\theta)$ centered at $O$ and, with a slight abuse of notation, we write
$u(\rho,\theta)$ in place of $u(\rho\cos\theta,\rho\sin\theta)$.

As a first step, we show that the angular derivative decreases the vanishing order at $P_t$ exactly by one,
whenever it maps an eigenfunction into an eigenfunction. In other words, the obstruction described in Remark
\ref{r:h1} always occurs, in case the vanishing order is $\frac12$.
\begin{lemma}\label{l:ordprim}
Let $u$ and $W$ be nontrivial eigenfunctions of the two problems in \eqref{eq:dnnd}, one for each problem,
associated with the same eigenvalue and such that $\partial_\theta W=u$ in $D^+$. Then
\[
\operatorname{ord}_{P_t}(W)=\operatorname{ord}_{P_t}(u)+1.
\]
\end{lemma}
\begin{proof}
Let $\alpha:=\operatorname{ord}_{P_t}(W)$ and let $\Psi$ denote the corresponding limit profile in
\eqref{eq:asym}. We first show that $\alpha\geq\frac32$. Assume by contradiction that $\alpha=\frac12$. Arguing as
in the proof of \eqref{eq:limitprofiles} (the chain rule argument used there holds true for every vanishing order)
we obtain that
\[
\eps^{1/2}\,u(P_t+\eps z)\to t\,\partial_y\Psi(z)
\qquad\text{as }\eps\to0,
\]
locally uniformly in $\overline{\R^2_+}\setminus\{0\}$, where $\partial_y\Psi\not\equiv0$ is homogeneous of degree
$-\frac12$. On the other hand, $u$ is bounded, by \eqref{eq:gradu}, so that the above limit is zero. Since $t\neq0$,
this is a contradiction. Then $\alpha\geq\frac32$ and Lemma \ref{l:trick} yields
$\operatorname{ord}_{P_t}(u)=\alpha-1$.
\end{proof}

Next we introduce the main object of this section. For any $u$ as above we define
\begin{equation}\label{eq:defw}
w(\rho,\theta):=-\int_\theta^\pi u(\rho,s)\,ds,
\qquad \rho\in(0,1],\ \theta\in[0,\pi].
\end{equation}
In other words, $w$ is the angular primitive of $u$ which vanishes on the radius $(-1,0)\times\{0\}$, that is the
one which does not contain the junction point. Since, for every $(\rho,\theta)\neq(t,0)$, the arc
$\{(\rho\cos s,\rho\sin s):s\in[\theta,\pi]\}$ does not contain $P_t$, we have that
$w\in C^\infty(\overline{D^+}\setminus\{O,P_t\})$ and that we can differentiate under the integral sign in
\eqref{eq:defw}. In particular, recalling that $u=0$ on $\partial^+D^+$,
\begin{equation}\label{eq:bcw}
\partial_\theta w=u\quad\text{in }D^+,
\qquad\qquad
w=0\quad\text{on }\partial^+D^+\cup\bigl((-1,0)\times\{0\}\bigr).
\end{equation}
Moreover, writing the equation for $u$ in polar coordinates, that is
\begin{equation}\label{eq:upolar}
\partial_{\rho\rho}u+\frac1\rho\,\partial_\rho u+\lambda u=-\frac1{\rho^2}\,\partial_{\theta\theta}u,
\end{equation}
and integrating with respect to the angular variable, we obtain
\begin{equation}\label{eq:eqw}
\Delta w+\lambda w
=\frac1{\rho^2}\int_\theta^\pi\partial_{ss}u(\rho,s)\,ds+\frac1{\rho^2}\,\partial_\theta u(\rho,\theta)
=\frac1{\rho^2}\,\partial_\theta u(\rho,\pi)
\qquad\text{in }D^+.
\end{equation}
Finally, since $\partial_\rho w(\rho,\theta)=-\int_\theta^\pi\partial_\rho u(\rho,s)\,ds$, the Cauchy--Schwarz
inequality yields
\begin{equation}\label{eq:radw}
\begin{split}
\int_{D^+}\left|\partial_\rho w\right|^2dx
&=\int_0^1\!\!\int_0^\pi\left|\int_\theta^\pi\partial_\rho u(\rho,s)\,ds\right|^2d\theta\,\rho\,d\rho\\
&\leq\pi^2\int_0^1\!\!\int_0^\pi\left|\partial_\rho u(\rho,s)\right|^2ds\,\rho\,d\rho
\leq\pi^2\int_{D^+}|\nabla u|^2\,dx,
\end{split}
\end{equation}
and analogously $\int_{D^+}w^2\,dx\leq\pi^2\int_{D^+}u^2\,dx$. Since, by \eqref{eq:bcw},
$|\nabla w|^2=(\partial_\rho w)^2+\rho^{-2}u^2$, we deduce that
\begin{equation}\label{eq:H1w}
w\in H^1(D^+)
\qquad\Longleftrightarrow\qquad
\int_{D^+}\frac{u^2}{\rho^2}\,dx<+\infty.
\end{equation}

To conclude these preliminaries, we recall some basic facts about the Bessel equation of order zero, which we write
as
\begin{equation}\label{eq:bessel0}
(\rho\,\phi')'+\lambda\rho\,\phi=0
\qquad\text{in }(0,+\infty).
\end{equation}
Two linearly independent solutions of \eqref{eq:bessel0} are
\[
J(\rho):=J_0\bigl(\sqrt{\lambda}\,\rho\bigr)
\qquad\text{and}\qquad
Y(\rho):=Y_0\bigl(\sqrt{\lambda}\,\rho\bigr),
\]
where $Y_0$ denotes the Bessel function of the second kind of order zero. The function $J$ is smooth in
$[0,+\infty)$, with $J(0)=1$ and $J'(0)=0$, and the Wronskian of $J$ and $Y$ satisfies (see
\cite[\S~3.63, p.~76, formula~(1)]{Watson})
\begin{equation}\label{eq:JY}
J(\rho)Y'(\rho)-J'(\rho)Y(\rho)=\frac{2}{\pi\rho}
\qquad\text{for every }\rho>0.
\end{equation}
As a consequence, $(Y/J)'=2/(\pi\rho J^2)$ near the origin, whence
\begin{equation}\label{eq:Y0}
Y(\rho)=\frac2\pi\log\rho+O(1),
\qquad
Y'(\rho)=\frac{2}{\pi\rho}+O\left(\rho\,|\log\rho|\right)
\qquad\text{as }\rho\to0^+.
\end{equation}
In particular, the solutions of \eqref{eq:bessel0} which are bounded near the origin are the multiples of $J$.

\subsection{An angular primitive for Neumann--Dirichlet eigenfunctions}\label{ss:primitiveN}

Since $t\in(0,1)$, the origin lies on the Neumann part of the diameter for the Neumann--Dirichlet problem, and the
value $u(O)$ is well defined for every $u\in E_\lambda(t)$. In such a case $w$ always satisfies the equation,
and the only obstruction is the value of $u$ at $O$.
\begin{proposition}\label{p:primitiveN}
Let $u\in E_\lambda(t)\setminus\{0\}$ and let $w$ be defined as in \eqref{eq:defw}. Then
\[
w\in F_\lambda(t)
\qquad\Longleftrightarrow\qquad
u(O)=0.
\]
Moreover, if $W\in F_\lambda(t)$ satisfies $\partial_\theta W=u$ in $D^+$, then $W=w$.
\end{proposition}
\begin{proof}
Since $\partial_\theta=x\,\partial_y$ on the diameter, the Neumann condition satisfied by $u$ on
$(-1,0)\times\{0\}$ reads $\partial_\theta u(\rho,\pi)=0$, for every $\rho\in(0,1)$. Then \eqref{eq:eqw} and
\eqref{eq:bcw} yield
\[
-\Delta w=\lambda w\quad\text{in }D^+,
\qquad\qquad
\partial_y w(x,0)=\frac1x\,u(x,0)=0\quad\text{for every }x\in(t,1),
\]
where we used the Dirichlet condition satisfied by $u$ on $(t,1)\times\{0\}$. Since $w$ vanishes on
$\partial^+D^+\cup\bigl((-1,0)\times\{0\}\bigr)$, again by \eqref{eq:bcw}, we are left to investigate the behavior
of $w$ on $(0,t)\times\{0\}$ and near $O$.

To this aim, let us define
\[
m(\rho):=w(\rho,0)=-\int_0^\pi u(\rho,s)\,ds.
\]
For every $\rho\in(0,t)$ the half-circle of radius $\rho$ centered at $O$ does not contain $P_t$, and both its
endpoints belong to $(-1,t)\times\{0\}$, where $\partial_y u=0$. Integrating \eqref{eq:upolar} on $(0,\pi)$ we
obtain
\[
(\rho\,m')'+\lambda\rho\,m=\frac1\rho\left[\partial_\theta u(\rho,\pi)-\partial_\theta u(\rho,0)\right]=0
\qquad\text{in }(0,t),
\]
that is, $m$ solves \eqref{eq:bessel0} in $(0,t)$. Since $u$ is smooth up to the boundary near $O$ (by even
reflection), we have that $m$ is bounded, and that $m(\rho)\to-\pi\,u(O)$ as $\rho\to0^+$. Recalling that
the bounded solutions of \eqref{eq:bessel0} are multiples of $J$, and that $J(0)=1$, we infer that
\begin{equation}\label{eq:wJ0}
w(x,0)=m(x)=-\pi\,u(O)\,J_0\bigl(\sqrt{\lambda}\,x\bigr)\qquad\text{for every }x\in(0,t).
\end{equation}
In particular, $w$ satisfies the Dirichlet condition on $(0,t)\times\{0\}$ if and only if $u(O)=0$.

Furthermore, in case $u(O)=0$ we have that $|u|\leq C\rho$ near $O$, while in case $u(O)\neq0$ we have that
$\rho^{-2}u^2\geq\frac12 u(O)^2\rho^{-2}$ for $\rho$ sufficiently small, and $\rho^{-2}$ is not integrable near $O$.
Recalling \eqref{eq:H1w}, we deduce that $w\in H^1(D^+)$ if and only if $u(O)=0$.

Let us assume that $u(O)=0$. Then $w\in H^1(D^+)$ vanishes on
$\partial D^+\setminus\bigl((t,1)\times\{0\}\bigr)$, that is $w\in H^{DN}_t$, and it satisfies both the equation
and the Neumann condition on $(t,1)\times\{0\}$. Arguing as in the proof of Lemma \ref{l:trick} (now with test
functions vanishing in a neighborhood of both $O$ and $P_t$) we deduce that $w$ is a weak solution of the
Dirichlet--Neumann problem, i.e. $w\in F_\lambda(t)$. On the other hand, in case $u(O)\neq0$ we have that
$w\notin H^1(D^+)$, and the first part of the proposition follows.

Finally, let $W\in F_\lambda(t)$ be such that $\partial_\theta W=u$ in $D^+$. By \eqref{eq:bcw}, the angular
derivative of $W-w$ vanishes in $D^+$, so that $W-w$ is a radial function. Since both $W$ and $w$ are
continuous up to $(-1,0)\times\{0\}$, where they vanish, we conclude that $W=w$.
\end{proof}

\subsection{An angular primitive for Dirichlet--Neumann eigenfunctions}\label{ss:primitiveD}

Next we turn to the case in which $u$ satisfies the Dirichlet condition near $O$, that is $u\in F_\lambda(t)$. In
such a case $u(O)=0$, and $w\in H^1(D^+)$; on the other hand, in general $w$ satisfies neither the equation nor
the Dirichlet condition on $(t,1)\times\{0\}$. To recover them, we need to add to $w$ a suitable radial function,
which may be singular at $O$.
\begin{proposition}\label{p:primitiveD}
Let $u\in F_\lambda(t)\setminus\{0\}$. There exists $W\in E_\lambda(t)$ such that $\partial_\theta W=u$ in $D^+$ if
and only if
\begin{equation}\label{eq:compat}
\int_0^t J_0\bigl(\sqrt{\lambda}\,x\bigr)\,\partial_y u(x,0)\,dx=0.
\end{equation}
Moreover, in such a case $W$ is unique.
\end{proposition}
\begin{proof}
We proceed through several steps. Throughout the proof $w$ is defined as in \eqref{eq:defw}, and we write
\[
m(\rho):=w(\rho,0),
\qquad
g(\rho):=\partial_\theta u(\rho,\pi),
\qquad
h(\rho):=\partial_\theta u(\rho,0),
\]
so that $m(\rho)=-\int_0^\pi u(\rho,s)\,ds$, while $g(\rho)=-\rho\,\partial_y u(-\rho,0)$ and
$h(\rho)=\rho\,\partial_y u(\rho,0)$, for $\rho\neq t$. Notice that $g$ is smooth in $[0,1]$, with $g(0)=0$.

\textbf{Step 1. Reduction to a radial problem.} Let $W$ be any function such that $\partial_\theta W=u$ in $D^+$.
By \eqref{eq:bcw} the angular derivative of $W-w$ vanishes in $D^+$, so that
\[
W(\rho,\theta)=w(\rho,\theta)+\psi(\rho),
\]
for a suitable function $\psi$. By \eqref{eq:eqw}, $W$ satisfies $-\Delta W=\lambda W$ in $D^+$ if and only if
\begin{equation}\label{eq:psi}
\psi''+\frac1\rho\,\psi'+\lambda\psi=-\frac{g(\rho)}{\rho^2}
\qquad\text{in }(0,1).
\end{equation}
In such a case, since $\partial_\theta=x\,\partial_y$ on the diameter, and $u=0$ on $(-1,t)\times\{0\}$,
\[
\partial_y W(x,0)=\frac1x\,u(x,0)=0\qquad\text{for every }x\in(-1,0)\cup(0,t),
\]
that is, $W$ satisfies the Neumann condition on $(-1,t)\times\{0\}$, except possibly at $O$. Finally, by
\eqref{eq:bcw}, and since $m(1)=0$, we have that $W$ vanishes on
$\partial^+D^+\cup\bigl((t,1)\times\{0\}\bigr)$ if and only if
\begin{equation}\label{eq:psim}
\psi(\rho)=-m(\rho)\qquad\text{for every }\rho\in(t,1].
\end{equation}

\textbf{Step 2. Construction of $\psi$.} Integrating \eqref{eq:upolar} on $(0,\pi)$ we obtain
\begin{equation}\label{eq:eqm}
m''+\frac1\rho\,m'+\lambda m=\frac{g(\rho)-h(\rho)}{\rho^2}
\qquad\text{in }(0,1)\setminus\{t\}.
\end{equation}
Since $h=0$ in $(t,1)$, by the Neumann condition satisfied by $u$, we have that $-m$ solves \eqref{eq:psi} in
$(t,1)$, consistently with \eqref{eq:psim}. Moreover, $m\in C^1((0,1])$. Indeed, by \eqref{eq:gradu}, and
since
\[
\left|(\rho\cos s,\rho\sin s)-P_t\right|^2=(\rho-t)^2+4\rho t\sin^2\frac s2\geq\frac{2t^2}{\pi^2}\,s^2
\qquad\text{for every }\rho\geq\frac t2,\ s\in[0,\pi],
\]
we have that $|\partial_\rho u(\rho,s)|\leq C s^{-1/2}$ for every $\rho\geq\frac t2$, $\rho\neq t$; then the
dominated convergence theorem applies to $m'(\rho)=-\int_0^\pi\partial_\rho u(\rho,s)\,ds$, as $\rho\to t$. As a
consequence, we can define $\psi\in C^1((0,1])$ by setting $\psi:=-m$ in $[t,1]$, and by extending it to
$(0,t)$ as the solution of \eqref{eq:psi} with Cauchy data
\begin{equation}\label{eq:cauchy}
\psi(t)=-m(t),\qquad\psi'(t)=-m'(t).
\end{equation}
Since both $\psi$ and $\psi'$ are continuous across $\rho=t$, and the right hand side of \eqref{eq:psi} is smooth,
$\psi$ solves \eqref{eq:psi} in the whole interval $(0,1)$; in particular, it is smooth in $(0,1]$. By Step 1, the
function
\[
W:=w+\psi
\]
belongs to $C^\infty(\overline{D^+}\setminus\{O,P_t\})$, it satisfies $\partial_\theta W=u$ in $D^+$, and
\begin{equation}\label{eq:probW}
\begin{cases}
-\Delta W=\lambda W & \text{in }D^+,\\
W=0 & \text{on }\partial^+D^+\cup\bigl((t,1)\times\{0\}\bigr),\\
\partial_\nu W=0 & \text{on }\bigl((-1,0)\cup(0,t)\bigr)\times\{0\}.
\end{cases}
\end{equation}
On the other hand, let $\widetilde W\in E_\lambda(t)$ be such that $\partial_\theta\widetilde W=u$ in $D^+$. By
Step 1 we have that $\widetilde W=w+\tilde\psi$, where $\tilde\psi$ solves \eqref{eq:psi} in $(0,1)$ and coincides
with $-m$ in $(t,1]$; by uniqueness for the Cauchy problem associated with \eqref{eq:psi} we obtain that
$\tilde\psi=\psi$, that is, $\widetilde W=W$. As a consequence, the proposition follows once we show that
\begin{equation}\label{eq:claimH1}
W\in H^1(D^+)
\qquad\Longleftrightarrow\qquad
\text{\eqref{eq:compat} holds true}.
\end{equation}
Indeed, in case $W\in H^1(D^+)$, by \eqref{eq:probW} we can argue as in the proof of Lemma \ref{l:trick} (now with
test functions vanishing in a neighborhood of both $O$ and $P_t$) to deduce that $W$ is a weak solution of the
Neumann--Dirichlet problem, i.e. $W\in E_\lambda(t)$.

\textbf{Step 3. Behavior of $\psi$ near the origin.} By the method of variation of constants, we can write
\[
\psi=AJ+BY\quad\text{in }(0,t],
\qquad\text{where}\qquad
A'J+B'Y=0,\quad A'J'+B'Y'=-\frac{g}{\rho^2}.
\]
Using \eqref{eq:JY} we obtain
\begin{equation}\label{eq:AB}
A'=\frac\pi2\,\frac{g}{\rho}\,Y,
\qquad
B'=-\frac\pi2\,\frac{g}{\rho}\,J,
\qquad
B=\frac{\pi\rho}{2}\left(\psi'J-\psi J'\right).
\end{equation}
Since $u$ is smooth up to the boundary near $O$ (by odd reflection), we have that $|g(\rho)|\leq C\rho$. Then, by
\eqref{eq:Y0}, $B'$ is bounded and $|A'|\leq C(1+|\log\rho|)$ near the origin, so that both $A$ and $B$ have finite
limits as $\rho\to0^+$. In particular, $B(\rho)=B(0)+O(\rho)$, where
\begin{equation}\label{eq:B0}
B(0):=\lim_{\rho\to0^+}B(\rho)=B(t)+\frac\pi2\int_0^t\frac{g(\rho)}{\rho}\,J(\rho)\,d\rho.
\end{equation}
Recalling that $\psi'=AJ'+BY'$ and that $J'(\rho)=O(\rho)$, by \eqref{eq:Y0} we infer that
\begin{equation}\label{eq:psilog}
|\psi(\rho)|\leq C\left(1+|\log\rho|\right),
\qquad
\psi'(\rho)=\frac{2B(0)}{\pi\rho}+O(1)
\qquad\text{as }\rho\to0^+.
\end{equation}

\textbf{Step 4. $B(0)=\frac\pi2\,\ell_O(u)$.} Comparing \eqref{eq:eqm} with the equation satisfied by $J$ we
obtain
\[
\left(\rho\left(Jm'-J'm\right)\right)'=\frac{g(\rho)-h(\rho)}{\rho}\,J(\rho)
\qquad\text{in }(0,t).
\]
Now, $\rho\left(Jm'-J'm\right)\to0$ as $\rho\to0^+$, since both $m$ and $m'$ are bounded near
the origin. Moreover, the right hand side above is integrable in $(0,t)$: indeed, $g(\rho)/\rho$ is bounded, while
$h(\rho)/\rho=\partial_y u(\rho,0)$ satisfies $|\partial_y u(\rho,0)|\leq C(t-\rho)^{-1/2}$, by \eqref{eq:gradu}.
Integrating in $(0,t)$, and recalling \eqref{eq:cauchy} and \eqref{eq:AB}, we obtain
\[
B(t)=-\frac{\pi t}{2}\left(J(t)m'(t)-J'(t)m(t)\right)
=\frac\pi2\int_0^t\frac{h(\rho)-g(\rho)}{\rho}\,J(\rho)\,d\rho.
\]
Substituting into \eqref{eq:B0} we conclude that
\[
B(0)=\frac\pi2\int_0^t\frac{h(\rho)}{\rho}\,J(\rho)\,d\rho
=\frac\pi2\int_0^t J_0\bigl(\sqrt{\lambda}\,x\bigr)\,\partial_y u(x,0)\,dx
=\frac\pi2\,\ell_O(u),
\]
where we used \eqref{eq:ellOplus}.

\textbf{Step 5. Conclusion.} Since $u$ vanishes on $(-1,t)\times\{0\}$, and it is smooth up to the boundary near
$O$, we have that $|u|\leq C\rho$ near $O$, and \eqref{eq:H1w} yields $w\in H^1(D^+)$. On the other hand, $\psi$
is smooth in $(0,1]$, and $\rho^{-2}$ is not integrable near $O$: by \eqref{eq:psilog}, the radial function $\psi$
belongs to $H^1(D^+)$ if and only if $B(0)=0$. Then Step 4 implies \eqref{eq:claimH1}, and the proposition follows.
\end{proof}

\subsection{Proof of Theorems \ref{t:primitive} and \ref{t:structure}}\label{ss:proofs}

We are ready to prove the main results of this section.
\begin{proof}[Proof of Theorem \ref{t:primitive}]
As we already noticed, we can assume that $t\in(0,1)$. In case $u\in E_\lambda(t)$, both the equivalence between
(i) and (ii) and the uniqueness of $W$ follow by Proposition \ref{p:primitiveN}, as $w\not\equiv0$ by
\eqref{eq:bcw}. In case $u\in F_\lambda(t)$, they follow by Proposition \ref{p:primitiveD}, recalling
\eqref{eq:ellOplus}. Finally, the relation between the vanishing orders of $W$ and $u$ is provided by Lemma
\ref{l:ordprim}.
\end{proof}
\begin{proof}[Proof of Theorem \ref{t:structure}]
Let $L:=\partial_\theta$ and
\[
S_E:=\bigl\{\operatorname{ord}_{P_t}(v):\ v\in E_\lambda(t)\setminus\{0\}\bigr\},
\qquad
S_F:=\bigl\{\operatorname{ord}_{P_t}(v):\ v\in F_\lambda(t)\setminus\{0\}\bigr\}.
\]
As shown in the first part of the proof of Theorem \ref{t:vanishing-orders}, $S_E$ has exactly
$\dim E_\lambda(t)$ elements, and analogously $S_F$ has exactly $\dim F_\lambda(t)$ elements. Moreover, by Lemma
\ref{l:trick}, if $\alpha\in S_E$ and $\alpha\geq\frac32$, then $\alpha-1\in S_F$, and the same holds true
exchanging the role of $S_E$ and $S_F$. We claim that
\[
S_E\cap S_F=\emptyset.
\]
Indeed, assume by contradiction that $u\in E_\lambda(t)$ and $v\in F_\lambda(t)$ have the same vanishing order
$k+\frac12$, $k\in\N\cup\{0\}$. Then, by Lemma \ref{l:trick}, both $L^ku$ and $L^kv$ have vanishing order
$\frac12$, and they are eigenfunctions of the two different problems, in contradiction with the last part of
Theorem \ref{t:higher}. As a consequence, $S:=S_E\cup S_F$ has exactly $M$ elements. Since
$S\subset\left\{\frac12,\frac32,\frac52,\dots\right\}$, and $\alpha-1\in S$ whenever $\alpha\in S$ and
$\alpha\geq\frac32$, we deduce that
\[
S=\left\{\tfrac12,\tfrac32,\dots,M-\tfrac12\right\},
\]
and that the elements of $S$ belong alternately to $S_E$ and to $S_F$. In particular, the dimensions of
$E_\lambda(t)$ and of $F_\lambda(t)$ differ at most by one.

Let now $u\in E_\lambda(t)\cup F_\lambda(t)$ be such that $\operatorname{ord}_{P_t}(u)=M-\frac12$. Notice that
$u$ is unique up to a multiplicative constant: indeed, two linearly independent eigenfunctions of the same problem
having the same vanishing order admit a linear combination having a larger one, while $M-\frac12=\max S$. Applying
iteratively Lemma \ref{l:trick} we obtain that the functions $u_q=L^qu$, $q=0,\dots,M-1$, satisfy (i) and (ii).
Moreover, the functions $u_q$ with $q$ even belong to the same eigenspace, and they are linearly independent, as
their vanishing orders are distinct; since their number coincides with the number of elements of $S$ of the
form $M-\frac12-2j$, $j\geq0$, that is with the dimension of such eigenspace (by the alternation property), they
form a basis of it. The same argument applies to the functions $u_q$ with $q$ odd, and (iii) follows. Finally,
for every $q\geq1$ we have that $u_q=\partial_\theta u_{q-1}$, where $u_{q-1}$ is an eigenfunction of the
complementary problem, and Theorem \ref{t:primitive} yields $\ell_O(u_q)=0$. On the other hand, in case
$\ell_O(u_0)=0$, Theorem \ref{t:primitive} would provide an eigenfunction having vanishing order
$M+\frac12\not\in S$, a contradiction.
\end{proof}

Theorem \ref{t:structure} has some straightforward implications. The first one concerns the eigenvalues which do
not belong to both spectra, and in particular the second ones.
\begin{corollary}\label{c:center}
Let $t\in(-1,1)\setminus\{0\}$ and assume that $\lambda$ belongs to exactly one of the spectra $\sigma_{ND}(t)$,
$\sigma_{DN}(t)$. Then $\lambda$ is simple and any associated eigenfunction $u$ satisfies
\[
\operatorname{ord}_{P_t}(u)=\frac12\qquad\text{and}\qquad\ell_O(u)\neq0.
\]
In particular, this is the case for the second eigenvalues of the problems in \eqref{eq:dnnd}: if $u_t$ is a
second eigenfunction which satisfies the Neumann condition near $O$, then $u_t(O)\neq0$, that is, $O$ does not
belong to the closure of the nodal set of $u_t$.
\end{corollary}
\begin{proof}
Since one of the two eigenspaces is trivial, Theorem \ref{t:structure} yields $M=1$, and the first part
follows. The second part is a consequence of Proposition \ref{p:intersection}.
\end{proof}

The second implication deals with simple eigenvalues, and it complements Corollary \ref{c:doublesimplicity}.
\begin{corollary}\label{c:simple-center}
Let $t\in(-1,1)\setminus\{0\}$ and let $\lambda$ be a simple eigenvalue of one of the problems in \eqref{eq:dnnd},
with associated eigenfunction $v$. Then $\lambda$ belongs to the spectrum of the complementary problem if and
only if
\[
\operatorname{ord}_{P_t}(v)\geq\frac32\qquad\text{or}\qquad\ell_O(v)=0.
\]
Moreover, if $\lambda$ is simple for both problems, then exactly one of the two associated eigenfunctions has
vanishing order $\frac32$ at $P_t$, while the other one has vanishing order $\frac12$, it is a multiple of the
angular derivative of the former, and it satisfies $\ell_O=0$.
\end{corollary}
\begin{proof}
Let $u_0,\dots,u_{M-1}$ be as in Theorem \ref{t:structure}. Since $\lambda$ is simple for one of the problems, we
have that $M\leq3$ and that $v$ is a multiple of $u_q$, for some $q$. If $\lambda$ does not belong to the
spectrum of the complementary problem then $M=1$, and Corollary \ref{c:center} applies. On the other hand, if
$M\geq2$, then either $q\geq1$, so that $\ell_O(v)=0$, or $q=0$, so that
$\operatorname{ord}_{P_t}(v)=M-\frac12\geq\frac32$. Finally, if $\lambda$ is simple for both problems then
$M=2$, and the two eigenfunctions are multiples of $u_0$ and of $u_1=\partial_\theta u_0$, respectively.
\end{proof}
Recall that, by Proposition \ref{p:shapeder}, in the previous corollary $\operatorname{ord}_{P_t}(v)\geq\frac32$
if and only if $t$ is a critical point of the eigenbranch through $\lambda$. In particular, at each
intersection point $t_j^*$ in Corollary \ref{cor:higher-nodal-junctions}, under the simplicity assumption the
eigenfunction of the branch which is not critical satisfies $\ell_O=0$.

\section{Consequences for Aharonov--Bohm eigenvalues and eigenfunctions}\label{a:AB}
The eigenvalue problem for Aharonov--Bohm operators in a domain $\Omega$ 
is 
\begin{equation}\label{eq:eige}
 \begin{cases}
  (i\nabla + A_a)^2 \varphi = \lambda \varphi &\text{in }\Omega\\
  \varphi=0 &\text{on }\partial \Omega.
 \end{cases}
\end{equation}
Here $A_a$ is the standard 2-dimensional vector potential of Aharonov--Bohm type:
\[
A_a(x_1,x_2) = \alpha \left(
-\frac{x_2-a_2}{(x_1-a_1)^2+(x_2-a_2)^2},
\frac{x_1-a_1}{(x_1-a_1)^2+(x_2-a_2)^2}
\right),
\]
where $a$ is often called the \emph{pole} of the operator and $\alpha$ is the circulation of the $A$ up to a multiplicative constant $2\pi$.
We then briefly recall  
some basic facts about Aharonov--Bohm operators.
For any 
$a \in \mathbb{R}^2$, we define $\theta_a \, : \, \mathbb{R}^2 \setminus 
\{ a\} \to [0,2\pi)$ the polar angle centered at $a$ such that
\begin{equation} \label{eq:polar-angle-a}
\theta_a(a + r( \cos t, \sin t)) = t, \quad \text{ for } t \in [0, 2 \pi).
\end{equation}
If $\alpha=\frac12$ then (see \cite{FelliFerreroTerracini2011,HHOO1999,AbatangeloNys2018} for deeper explanations)
that $2 A_a$ is gauge equivalent to $0$, as 
$
2 A_a = - i e^{- i \theta_a} \nabla e^{i \theta_a} = \nabla \theta_a.
$ 
Introducing the antilinear and antiunitary operator
\[
K_a u = e^{i \theta_a} \overline{u}.
\]
which 
depends on the position of the pole $a\in \Omega$ through the angle $\theta_a$,
then $(i \nabla + A_a)^2$ and $K_a$ commute.
The restriction of the scalar product induced by the operator to $L^2_{K_a}(\Omega):= \{ u \in L^2(\Omega,\C) \, : \, K_a u = u \}$ (the set of the so-called \emph{$K_a$-real} functions) gives 
it the structure of a real Hilbert space and
commutation implies that the eigenspaces are stable under the action of $K_a$. Then
we can find a basis of $L^2_{K_a} (\Omega)$ formed by $K_a$-real eigenfunctions of 
$(i \nabla + A_a)^2$.
Being allowed to consider $K_a$-real eigenfunctions of $(i \nabla + A_a)^2$ 
allows to reduce the analysis to the real operator $(i \nabla + A_a)^2_{L^2_{K_a}(\Omega)}$ 
in the real space $L^2_{K_a}(\Omega)$.

If, in addition, the domain $\Omega$ is symmetric with respect to the $x_1$-axis and the pole $a=(t,0)$ for $t\in(-1,1)$ - as in the case of the disk (see also \cite[Section 3.2]{Abatangelo2019}), one can introduce the maps 
\[
\sigma(x,y)=(x,-y) \text{ and }\Sigma u = \overline{u\circ\sigma}.
\]
We have that $\Sigma$ and
$(i\nabla+A_a)^2$ commute (see \cite[Section 5]{BNHHO09}), as well as
$\Sigma$ and $K_a$. This means $L^2_{K_a}$ is stable under
the action of $\Sigma$. Thus, if we write
\[
L^2_{K_a,\Sigma}(\Omega)
:= L^2_{K_a}(\Omega)\cap\ker(\Sigma-Id),
\qquad
L^2_{K_a,a\Sigma}(\Omega)
:= L^2_{K_a}(\Omega)\cap\ker(\Sigma+Id),
\]
then we have the orthogonal decomposition
\begin{equation}\label{eq:orthogonal-decomposition}
L^2_{K_a}(\Omega)
=
L^2_{K_a,\Sigma}(\Omega)
\oplus
L^2_{K_a,a\Sigma}(\Omega).
\end{equation}
We can therefore define the operators
$(i\nabla+A_a)^2_{\Sigma}$ and
$(i\nabla+A_a)^2_{a\Sigma}$,
restrictions of $(i\nabla+A_a)^2$ to
$L^2_{K_a,\Sigma}(\Omega)$ and
$L^2_{K_a,a\Sigma}(\Omega)$, respectively.
The spectrum of $(i\nabla+A_a)^2$ is the union
(counted with multiplicities) of the spectra of
$(i\nabla+A_a)^2_{\Sigma}$ and
$(i\nabla+A_a)^2_{a\Sigma}$. More precisely, we have the following two results on spectra and eigenfunctions.

\begin{proposition}[\cite{BNHHO09}]\label{p:unionofspectra1}
Let \(\Omega\) be the unit disk, let \(a=(t,0)\) with \(t\in(-1,1)\),
and assume \(\alpha=\frac12\).
The set of the eigenvalues of problem \eqref{eq:eige},
$\{\lambda_j(t)\}_{j\geq 1}$ depending on $t$, is the union
(counted with multiplicity) of the sequences
$\{\lambda_j^{DN}(t)\}_{j\geq 1}$ and
$\{\lambda_j^{ND}(t)\}_{j\geq 1}$,
with $\{\lambda_j^{DN}(t)\}_{j\geq 1}$ and
$\{\lambda_j^{ND}(t)\}_{j\geq 1}$
being the set of the eigenvalues of the
Dirichlet--Neumann and Neumann--Dirichlet
problems \eqref{eq:dnnd}, respectively.
\end{proposition}

\begin{proposition}[{\cite[Propositions 5.7 and 5.8]{BNHHO09}}]\label{p:unionofspectra2}
Let \(\Omega\) be the unit disk, let \(a=(t,0)\) with \(t\in(-1,1)\),
and assume \(\alpha=\frac12\).
If $u$ is a $K_a$-real $\Sigma$-invariant
eigenfunction of $(i\nabla+A_a)^2$, then the
restriction to $D^+$ of
$e^{-\frac{i}{2}\theta_a}u$
is a real eigenfunction of the
Dirichlet--Neumann problem in \eqref{eq:dnnd}.
If $u$ is a $K_a$-real $a\Sigma$-invariant
eigenfunction of $(i\nabla+A_a)^2$, then the
restriction to $D^+$ of
$e^{-\frac{i}{2}\theta_a}u$
is a real eigenfunction of the
Neumann--Dirichlet problem in \eqref{eq:dnnd}.
Conversely, if $v$ is an eigenfunction of the
Dirichlet--Neumann problem in $D^+$ and
$\tilde v$ is the odd extension of $v$ in $D$,
the function
$e^{\frac{i}{2}\theta_a}\tilde v$
is a ($K_a$-real) $\Sigma$-invariant
eigenfunction of $(i\nabla+A_a)^2$.
If $v$ is an eigenfunction of the
Neumann--Dirichlet problem in $D^+$, if
$\tilde v$ is the even extension of $v$ in $D$,
the function
$e^{\frac{i}{2}\theta_a}\tilde v$
is a ($K_a$-real) $a\Sigma$-invariant
eigenfunction of $(i\nabla+A_a)^2$.
\end{proposition}
Note that in the original paper \cite{BNHHO09} $\theta_a\in(-\pi,\pi)$, so the odd and even symmetries are switched in the statement. 
About $K_a$-real eigenfunctions' asymptotic behavior, we recall that
there exist $k\in\N$ odd, $\beta\in \R\setminus\{0\}$ and
$\omega\in \big[0,\frac{2\pi}{k}\big)$ such that
\begin{equation}\label{eq:131}
  r^{-k/2} u(a+(r\cos \varphi,r\sin \varphi)) \to 
  \beta e^{i\frac \varphi2}
  \sin\big(\tfrac k2(\varphi-\omega)\big) \quad \text{in }C^{1,\tau}([0,2\pi],\C)
\end{equation}
as $r\to0^+$ for all $\tau\in (0,1)$, see for instance \cite[Proposition 2.1]{AF2025}. 
In this case we write
\[
\operatorname{ord}_a(u)=\frac k2,
\]
so that $u$ has exactly $k$ nodal lines ending at $a$; we also set
$\operatorname{ord}_a(0)=+\infty$.

\begin{lemma}\label{l:AB-orders}
Let $\Omega$ be the unit disk, $\alpha=\frac12$ and $a=(t,0)$ with $t\in(-1,1)$.
\begin{enumerate}[(i)]
\item If $v$ is an eigenfunction of one of the two problems in \eqref{eq:dnnd} and
$u$ is the corresponding $K_a$-real eigenfunction of $(i\nabla+A_a)^2$ given by
Proposition \ref{p:unionofspectra2}, then
$\operatorname{ord}_a(u)=\operatorname{ord}_{P_t}(v)$.
\item If $u$ is a $K_a$-real eigenfunction of $(i\nabla+A_a)^2$ and
\[
u_s:=\tfrac12(u+\Sigma u),\qquad u_a:=\tfrac12(u-\Sigma u),
\]
then
$\operatorname{ord}_a(u)=\min\{\operatorname{ord}_a(u_s),\operatorname{ord}_a(u_a)\}$.
\end{enumerate}
\end{lemma}
\begin{proof}
(i) By Proposition \ref{p:unionofspectra2}, $u=e^{\frac{i}{2}\theta_a}\tilde v$, being $\tilde v$ the even or odd extension of $v$ to the disk. Both reflections preserve the vanishing order and the gauge term has modulus 1.

(ii) We note that $\operatorname{ord}_a(f+g)\geq \min\{ \operatorname{ord}_a(f),\operatorname{ord}_a(g)\}$. Since $\operatorname{ord}_a(\Sigma u)=\operatorname{ord}_a(u)$ then $\operatorname{ord}_a(u_s)\geq \operatorname{ord}_a(u)$ and $\operatorname{ord}_a(u_a)\geq \operatorname{ord}_a(u)$ in the same way. Since $u=u_s+u_a$ we can complete the proof. 
\end{proof}

In what follows we list several consequences of our results in the context of Aharonov-Bohm eigenvalues. They enhance and 
enlarge the results obtained in \cite{BonnaillieHelffer2013}, where the authors observed the opposite monotonicity of the two mixed spectra
as the pole moves along a radius of the disk.

In the case $k=3$ we call the pole $a$ a \emph{triple point}. It is worth highlighting the special case of $\lambda_3(t)$ in \eqref{eq:eige}. 

\begin{corollary}\label{c:uniquetriplepointAB}
    In \eqref{eq:eige} assume that $\Omega$ is the unit disk, $\alpha=\frac12$ and $\lambda=\lambda_3$. Let $u$ be a $K_a$-real eigenfunction. Then the only triple point for $u$ is $a=0\in D$. In this case, $\lambda_3(0)=\lambda_4(0)$ and any eigenfunction $u$ shows exactly three nodal lines ending at the pole $a=0$.
\end{corollary}
\begin{proof}
By rotational invariance we can assume that $a=(t,0)$ for $t\in(-1,1)$, so that $\lambda(a)=\lambda(t)$ with a little abuse of notation.
According to Proposition \ref{p:unionofspectra1} and Theorem \ref{t:monotonicity}, if $t\geq0$ then $\lambda_3(t)=\lambda_2^{ND}(t)$, whereas if $t\leq0$ then $\lambda_3(t)=\lambda_2^{DN}(t)$. When $t=0$, by symmetry we have $\lambda_3(0)=\lambda_2^{ND}(0)=\lambda_2^{DN}(0)=\lambda_4(0)$ (see \cite[Remark 2.5]{Abatangelo2019}). By Theorem \ref{t:uniquetriplepoint}, Proposition \ref{p:unionofspectra2} and \cite[Section 3.2]{Abatangelo2019} we obtain the result. 
\end{proof}
Moreover, as a consequence of Theorem \ref{t:multiplicity}, we have the following result.
\begin{corollary}\label{c:multiplicityAB}
    In \eqref{eq:eige} assume that $\Omega$ is the unit disk, $\alpha=\frac12$, $a\neq0$ and let $u$ be a $K_a$-real eigenfunction with asymptotic behavior \eqref{eq:131}. Then the multiplicity of $\lambda$ is greater than or equal to $\frac{k}{2}+\frac12$.
\end{corollary}
\begin{proof}
By rotational invariance we can assume that $a=(t,0)$ with $t\neq0$. Let $u_s$, $u_a$ be defined as in Lemma
\ref{l:AB-orders}: by point (ii) of such lemma, at least one of them has vanishing order $\frac k2$ at $a$. Then,
by Proposition \ref{p:unionofspectra2} and by point (i) of Lemma \ref{l:AB-orders}, one of the problems in
\eqref{eq:dnnd} admits an eigenfunction associated with $\lambda$ and having vanishing order
$\frac k2=\frac{2m+1}{2}$ at $P_t$, where $m:=\frac{k-1}{2}$. By Theorem \ref{t:multiplicity} (which holds true
also exchanging the role of the two problems) we obtain that
$\dim E_\lambda(t)+\dim F_\lambda(t)\geq m+1=\frac k2+\frac12$, and the conclusion follows by Proposition
\ref{p:unionofspectra1}.
\end{proof}

\begin{corollary}\label{cor:AB-vanishing-orders}
In \eqref{eq:eige} assume that $\Omega$ is the unit disk, $\alpha=\frac12$, $a\neq0$. Suppose that $\lambda$ is an eigenvalue with
multiplicity $m$ and eigenspace $\mathcal E_\lambda^a$ (here and below we consider the real space of the $K_a$-real eigenfunctions, which has dimension $m$). Then
\[
\left\{
\operatorname{ord}_a u:
u\in\mathcal E_\lambda^a\setminus\{0\}
\right\}
=
\left\{
\frac12,\frac32,\ldots,m-\frac12
\right\}.
\]
Moreover, $\mathcal E_\lambda^a$ admits a basis of $K_a$-real
eigenfunctions $u_1,\ldots,u_m$ such that
\(
\operatorname{ord}_a u_j=j-\frac12\),
for \(j=1,\ldots,m.\)
\end{corollary}
\begin{proof}
By rotational invariance, we may assume that $a=(t,0)$ with
$t\ne0$. By Propositions \ref{p:unionofspectra1} and \ref{p:unionofspectra2} the magnetic eigenspace is the direct sum
$E_\lambda(t)\oplus F_\lambda(t)$, whose dimensions sum to $m$, the vanishing orders being preserved by Lemma \ref{l:AB-orders}. 
By Theorem~\ref{t:vanishing-orders}, the vanishing orders in
each nontrivial mixed eigenspace form a progression of step $2$,
starting at either $1/2$ or $3/2$. The Green identity used in
Section~\ref{s:higher} excludes order $1/2$ in both sectors simultaneously. If both started at $\frac32$, applying $\partial_\theta$ to an
eigenfunction of order $\frac32$ one would find an element of
order $\frac12$ in the other eigenspace, thanks to Lemma \ref{l:trick}.
Thus the two progressions are disjoint. In order to prove that their union contains
exactly $m$ elements, we invoke Corollary \ref{c:multiplicityAB}: being $m$ the multiplicity of $\lambda$ by assumption, then any $K_a$-real eigenfunction has a vanishing order less than or equal to $m-\frac12$.  Therefore
the union is precisely
\(
\left\{\frac12,\frac32,\ldots,m-\frac12\right\}
\).
Finally, we choose an eigenfunctions for each vanishing orders in this set: they are $m$ linearly independent eigenfunctions, forming a basis of $\mathcal E_\lambda^a$. Any linear combination of them has a vanishing order equal to the minimal one in the combination, so the proof is concluded.
\end{proof}

\begin{corollary}\label{c:AB-multiple}
In \eqref{eq:eige} assume that $\Omega$ is the unit disk, $\alpha=\frac12$ and
$a\neq0$, and let $\lambda$ be an eigenvalue. Then $\lambda$ is multiple if and
only if it admits a $K_a$-real eigenfunction having at least three nodal lines
ending at the pole $a$, that is with $k\geq3$ in \eqref{eq:131}.
\end{corollary}
\begin{proof}
By Corollary \ref{cor:AB-vanishing-orders}, the vanishing orders at $a$ of the
eigenfunctions associated with $\lambda$ are exactly
$\frac12,\frac32,\ldots,m-\frac12$, where $m$ is the multiplicity of $\lambda$.
This set contains an element greater than or equal to $\frac32$ if and only if
$m\geq2$.
\end{proof}

\begin{corollary}\label{c:AB-nocritical}
In \eqref{eq:eige} assume that $\Omega$ is the unit disk, $\alpha=\frac12$ and
$a\neq0$, and suppose that the eigenvalue $\lambda_j(a)$ is simple. Then the map
$b\mapsto\lambda_j(b)$ is differentiable at $a$ and
\[
\nabla\lambda_j(a)=\mp\frac\pi4\,c_1^2\,\frac{a}{|a|}\neq0,
\]
where the sign is $-$ if the associated $K_a$-real eigenfunction is
$a\Sigma$-invariant and $+$ if it is $\Sigma$-invariant, and $c_1\neq0$ is the
coefficient appearing in Proposition \ref{p:shapeder} for the corresponding
eigenfunction of \eqref{eq:dnnd}, normalized in $L^2(D^+)$. In particular, $a$ is
not a critical point of $\lambda_j$.
\end{corollary}
\begin{proof}
By rotational invariance we can assume that $a=(t,0)$ with $t\in(0,1)$. By
Proposition \ref{p:unionofspectra1}, since $\lambda:=\lambda_j(a)$ is simple, it
belongs to exactly one of the spectra $\sigma_{ND}(t)$ and $\sigma_{DN}(t)$, and
it is simple for the corresponding problem. Let us assume that
$\lambda=\lambda_i^{ND}(t)\notin\sigma_{DN}(t)$ for some $i\geq1$, the other case
being analogous, and let $v_t$ be an associated eigenfunction, normalized in
$L^2(D^+)$. By Theorem \ref{t:higher} we have
$\operatorname{ord}_{P_t}(v_t)=\frac12$, that is $c_1(t)\neq0$.

By the continuity of the eigenbranches of the two mixed problems (Lemma
\ref{l:continuity1}) and Proposition \ref{p:unionofspectra1}, there exists
$\delta>0$ such that
\[
\lambda_j\bigl((s,0)\bigr)=\lambda_i^{ND}(s)
\qquad\text{for every }s\in(t-\delta,t+\delta).
\]
Then, by rotational invariance,
$\lambda_j(b)=\lambda_i^{ND}(|b|)$ for every $b$ in a neighborhood of $a$. Since
$\lambda_i^{ND}$ is differentiable at $t$ (see Section \ref{sec:second_branch}),
Proposition \ref{p:shapeder} and the chain rule yield
\[
\nabla\lambda_j(a)=(\lambda_i^{ND})'(t)\,\frac{a}{|a|}
=-\frac\pi4\,c_1(t)^2\,\frac{a}{|a|}\neq0,
\]
and the proof is concluded.
\end{proof}

\begin{remark}\label{r:AB-final}
Corollary \ref{c:AB-nocritical} is consistent with the general results in
\cite{AbatangeloFelli2015,BonnaillieNorisNysTerracini2014,Lena2015}, where the behaviour
of simple eigenvalues with respect to the position of the pole is related to the
number of nodal lines of the associated eigenfunction at the pole. On the other
hand, multiple eigenvalues with $a\neq0$ do occur in the disk: by Corollary
\ref{cor:higher-nodal-junctions} and Proposition \ref{p:unionofspectra1}, for every
$j\geq3$ and every pole $a$ with $|a|=|t_j^*|$ the value
$\lambda_j^{ND}(t_j^*)=\lambda_{j+1}^{DN}(t_j^*)$ is an eigenvalue of
\eqref{eq:eige} of multiplicity at least two and, by Corollary
\ref{c:AB-multiple}, it admits a $K_a$-real eigenfunction with at least three
nodal lines ending at $a$.
\end{remark}

Finally, Theorem \ref{t:primitive} provides some information about the behavior at the center of the disk of the
eigenfunctions of \eqref{eq:eige}, when the pole is not located there.
\begin{corollary}\label{c:AB-center}
In \eqref{eq:eige} assume that $\Omega$ is the unit disk, $\alpha=\frac12$ and $a=(t,0)$ with $t\in(0,1)$, and let
$u$ be a $K_a$-real eigenfunction associated with the eigenvalue $\lambda$.
\begin{enumerate}[(i)]
\item If $u$ is $a\Sigma$-invariant and $u(0)=0$, then $\lambda$ is multiple.
\item If $\lambda$ is simple, then either $u$ is $\Sigma$-invariant, and it vanishes on the segment
$(-1,t)\times\{0\}$, or $u(0)\neq0$.
\end{enumerate}
\end{corollary}
\begin{proof}
Let $u$ be $a\Sigma$-invariant. By Proposition \ref{p:unionofspectra2}, the restriction $v$ to $D^+$ of
$e^{-\frac{i}{2}\theta_a}u$ is an eigenfunction of the Neumann--Dirichlet problem in \eqref{eq:dnnd}, which
satisfies the Neumann condition near $O$, as $t>0$. Since $\theta_a$ is continuous near the origin, with
$\theta_a(0)=\pi$, we have that $u(0)=i\,v(O)$. Then, in case $u(0)=0$, we obtain $\ell_O(v)=v(O)=0$, and Theorem
\ref{t:primitive} implies that $\lambda\in\sigma_{ND}(t)\cap\sigma_{DN}(t)$. By Proposition
\ref{p:unionofspectra1}, (i) follows.

Let now $\lambda$ be simple, and let $u_s$, $u_a$ be defined as in Lemma \ref{l:AB-orders}. Since they are
orthogonal, by \eqref{eq:orthogonal-decomposition}, and they both belong to the same one-dimensional real space of
$K_a$-real eigenfunctions, one of them vanishes, that is, $u$ is either $\Sigma$-invariant or $a\Sigma$-invariant.
In the latter case, (i) yields $u(0)\neq0$. In the former one, by Proposition \ref{p:unionofspectra2},
$e^{-\frac{i}{2}\theta_a}u$ coincides in $D^+$ with an eigenfunction of the Dirichlet--Neumann problem in
\eqref{eq:dnnd}, which vanishes on $(-1,t)\times\{0\}$, and (ii) follows.
\end{proof}

\bigskip\textbf{Acknowledgments.} Work partially supported by the MUR grant Dipartimento di Eccellenza 2023-2027; 
the authors are members of the INdAM-GNAMPA group (``Gruppo Nazionale per l'Analisi Matematica, la Probabilit\`a e le loro 
Applicazioni -- Istituto Nazionale di Alta Matematica'').

\bigskip\noindent {\bf Conflict of interest statement.} The authors claim there are no competing interests to declare. 

\bigskip\noindent {\bf Data availability statement.}
No new data were created or analysed during this study. Data sharing is not applicable to this article.

\bigskip\noindent {\bf AI statement.} AI tools were used for proofreading the manuscript and to assist in
simplifying and refining the presentation of some proofs. The authors assume full responsibility
for the mathematical content and the references.

\bibliographystyle{acm}
\bibliography{biblio}

\end{document}